\documentclass[11pt]{article}

\usepackage{amssymb}
\usepackage{amsmath}
\usepackage{mathtools}
\usepackage{vmargin}
\usepackage{amsthm}
\numberwithin{equation}{section}

\newcommand{\remitemref}[2]{Remark~\hyperref[#2]{\ref*{#1}~\ref*{#2}}}
\newcommand{\propitemref}[2]{Proposition~\hyperref[#2]{\ref*{#1}~\ref*{#2}}}
\usepackage{authblk}
\usepackage{hyperref}
\usepackage{orcidlink}
\hypersetup{%
  colorlinks=true,
  linkcolor=blue!50!black,
  citecolor=red!50!black,
  urlcolor=RoyalBlue,
  pdftitle={Global regular solutions and their large-time behaviour in one-dimensional thermoelasticity with temperature-dependent heat conductivity and nonlinear thermal stress},
  pdfauthor={Piotr Micha{\l} Bies, Mario Fuest},
  pdfkeywords={},
  bookmarksopen=true,
}

\usepackage{xcolor}
\definecolor{RoyalBlue}{cmyk}{1,0.5,0,0} 

\usepackage[T1]{fontenc}

\setmarginsrb{20mm}{20mm}{20mm}{20mm}{10mm}{10mm}{10mm}{10mm}

\makeatletter
\renewenvironment{proof}[1][\proofname]{\par
  \pushQED{\qed}%
  \normalfont \topsep0\p@\relax
  \trivlist
  \item[\hskip\labelsep\scshape
  #1\@addpunct{.}]\ignorespaces
}{%
  \popQED\endtrivlist\@endpefalse
}
\renewcommand\paragraph{\@startsection{paragraph}{4}{\z@}{1.5ex \@plus .5ex \@minus .2ex}{-1em}{\normalfont\normalsize\bfseries}}
\def\thm@space@setup{\thm@preskip=3\p@ \@plus1\p@ \@minus\p@ \thm@postskip=\z@}
\def\@listI{\leftmargin\leftmargini \parsep 2\p@ \@plus1\p@ \@minus\p@ \topsep \z@ \@plus1\p@ \itemsep \parsep}
\let\@listi\@listI
\makeatother

\theoremstyle{definition}
\newtheorem{defi}{Definition}[section]
\newtheorem{rem}[defi]{Remark}
\theoremstyle{plain}
\newtheorem{tw}[defi]{Theorem}
\newtheorem{lem}[defi]{Lemma}
\newtheorem{prop}[defi]{Proposition}

\newcommand{\no}{\mathbb{N}_0}
\newcommand{\iab}{\int_a^b}
\newcommand{\eps}{\varepsilon}
\newcommand{\lab}[1]{L^{#1}(a,b)}
\newcommand{\hab}{H^1(a,b)}
\newcommand{\habo}{H^1_0(a,b)}
\newcommand{\loc}{\operatorname*{loc}}
\newcommand{\kf}{K_f}

\newcommand{\hp}{\hphantom}
\newcommand{\pe}{\mathrel{\hp{=}}}

\newcommand{\R}{\mathbb{R}}
\newcommand{\N}{\mathbb{N}}

\newcommand{\mc}[1]{\mathcal{#1}}
\newcommand{\ur}[1]{\mathrm{#1}}
\newcommand{\ure}{\ur{e}}

\newcommand{\defs}{\coloneqq}
\newcommand{\sfed}{\eqqcolon}

\newcommand{\diff}{\,\mathrm{d}}
\newcommand{\dt}{\,\mathrm{d}t}
\newcommand{\ds}{\,\mathrm{d}s}

\newcommand{\ddt}{\frac{\mathrm{d}}{\mathrm{d}t}}

\newcommand{\ol}{\overline}
\newcommand{\wh}{\widehat}

\title{Global regular solutions and their large-time behaviour in one-dimensional thermoelasticity with temperature-dependent \\ heat conductivity and nonlinear thermal stress}
\author[1]{Piotr Micha{\l} Bies\,\orcidlink{0000-0001-5385-1210}\footnote{E-mail: piotr.bies@pw.edu.pl}}
\author[2,3]{Mario Fuest\,\orcidlink{0000-0002-8471-4451}\footnote{E-mail: fuest@ifam.uni-hannover.de}}
\affil[1]{Faculty of Mathematics and Information Sciences, Warsaw University of Technology, \protect\\ Ul.\ Koszykowa 75, 00-662 Warsaw, Poland}
\affil[2]{Leibniz Universit\"at Hannover, Institut f\"ur Angewandte Mathematik, \protect\\ Welfengarten 1, 30167 Hannover, Germany}
\affil[3]{Institut f\"ur Mathematik, Universit\"at Kassel, \protect\\ Heinrich-Plett Str.\ 40, 34132 Kassel, Germany}
\date{\vspace{-2.5em}}

\begin{document}
\maketitle

\begin{abstract}
\setlength{\parindent}{0pt}
\setlength{\parskip}{0.25\baselineskip plus 1pt}
\noindent
We study the one-dimensional thermoelastic system
\begin{align*}
  \begin{cases}
    u_{tt} - u_{xx} = -\big(f(\theta)\big)_x, \\
    \theta_t - \big(D(\theta) \theta_x\big)_x = -f(\theta) u_{xt}
  \end{cases}
\end{align*}
in a bounded interval with homogeneous Dirichlet boundary conditions for the displacement $u$ and homogeneous Neumann boundary conditions for the temperature $\theta$.
Here, the heat conductivity $D$ may depend nonlinearly on the temperature, with $D(s) \ge k_D (s+1)^{m-1}$ for some $k_D, m > 0$,
and the coupling function $f$ satisfies $f(0) = 0$ and $0 < f'(s) \le K_f (s+1)^{\alpha-1}$ for some $K_f > 0$ and $\alpha \in \mathbb{R}$.

Provided that $\alpha < m + \frac12$,
we prove global existence and uniqueness of strong solutions for sufficiently regular initial data with strictly positive temperature. The solutions are uniformly bounded in time, and the temperature is uniformly bounded away from zero.

Moreover, we show that these solutions converge to the equilibrium consisting of the flat string at rest and the spatially homogeneous temperature determined by conservation of energy.

\textbf{Key words:} 1D thermoelasticity; temperature-dependent heat conductivity; global strong solutions; convergence to equilibrium; Moser iteration \\
\textbf{Mathematics Subject Classification (MSC 2020):} 35Q74, 35M33, 35B40, 35B45, 74F05
\end{abstract}

\section{Introduction}\label{sec:intro}
In this paper, we study the one-dimensional thermoelastic system
\begin{equation}\label{eqf}
  \begin{cases}
    u_{tt} - u_{xx} = -\big(f(\theta)\big)_x,                                  & \text{in } (a, b) \times (0, \infty), \\
    \theta_t - \big(D(\theta) \theta_x\big)_x = -f(\theta) u_{xt},              & \text{in } (a, b) \times (0, \infty), \\
    u = \theta_x = 0,                                                          & \text{on } \{a, b\} \times (0, \infty), \\
    u(\cdot, 0) = u_0,\ u_t(\cdot, 0) = v_0,\ \theta(\cdot, 0) = \theta_0 > 0, & \text{in } (a, b),
  \end{cases}
\end{equation}
for the displacement $u$ and the absolute temperature $\theta$ of a thermoelastic string occupying the interval $(a, b)$, $a < b$.
Here, the stress is given by $u_x - f(\theta)$, that is, $f$ describes the thermal stress, which is linear in the classical theory (cf.\ \cite{Rackebook});
for the general constitutive framework of one-dimensional nonlinear thermoelasticity, we refer to \cite[Section~2]{Hrusa2},
and nonlinear $f$ have been considered in \cite{WinklerRoughSolutions2026}, \cite{WinklerSimpleModel2026}, \cite{WinklerLargeTimeStabilization2026}.
Moreover, $D$ is the heat conductivity, which typically depends on the temperature in real materials (cf.\ \cite{NodaThermalStresses1991}, \cite{AshcroftMerminSolidState1976}).
For the prototypical choices $D \equiv 1$ and $f(s) = s$, \eqref{eqf} becomes the simplified model of one-dimensional nonlinear thermoelasticity studied in \cite{TC2}, \cite{BC1}, \cite{BC2} (see \cite[Section~1]{TC2} for a derivation from the balance laws of continuum mechanics).

Formally, smooth solutions of \eqref{eqf} satisfy the energy identity
\begin{align}\label{eq:main:energy}
  \frac12 \iab u_t^2(\cdot, t) + \frac12 \iab u_x^2(\cdot, t) + \iab \theta(\cdot, t)
  = \frac12 \iab v_0^2 + \frac12 \iab u_{0, x}^2 + \iab \theta_0
\end{align}
for all $t \ge 0$.
Moreover, with $F(s) \defs \int_s^1 \frac{1}{f(\sigma)} \diff\sigma$ for $s \in (0, \infty)$,
the entropy-type functional $- \iab F(\theta)$ (which for $f(s) = s$ reduces to the physical entropy $\iab \ln \theta$) is nondecreasing.
These two properties correspond to the first and second law of thermodynamics and play a central role in our analysis.

\paragraph{Background.}
The mathematical analysis of thermoelasticity has a long history, and we refer to the monograph \cite{Rackebook} and the survey \cite{RackeThermoelasticityHandbook2009} for an overview.
In linear thermoelasticity, the coupling term in the heat equation is linearized around a reference temperature, that is, $f(\theta) u_{xt}$ is replaced by $\mu u_{xt}$ for some $\mu > 0$;
for such models, existence and decay of solutions are well understood (\cite{DafermosLinearThermoelasticity1968}, \cite{LebeauZuazuaDecayRates1999}, \cite{KochSlowDecayLinear2000}),
but they do not preserve the positivity of the absolute temperature (cf.\ \cite[Section~1]{TC2}).
For the full equations of nonlinear thermoelasticity in one space dimension, in which also the elastic part is nonlinear,
smooth solutions exist locally in time (\cite{Slem}, \cite{Racke1}) and globally for small perturbations of equilibria, in which case they stabilize
(\cite{Slem}, \cite{JiangGlobalSmooth1990}, \cite{Racke2}, \cite{Racke3}, \cite{Hrusa2}),
whereas singularities may form for large data (\cite{DafHsi}, \cite{Hrusa1});
see \cite{RackeCauchy3D1990} and \cite{RackeBlowup1990} for corresponding results in three dimensions.
For large data, generalized solution concepts have been considered instead,
for instance measure-valued solutions for polyconvex adiabatic thermoelasticity in \cite{ChristoforouEtAlMeasureValued2019}.

In the simplified model, that is, \eqref{eqf} with $D \equiv 1$ and linear $f$, the elastic part is linear and the nonlinearity is concentrated in the thermal coupling,
which makes large-data results accessible.
Global weak solutions with defect measure have been constructed in \cite{CMT} for a three-dimensional version, also with non-constant heat capacity and heat conductivity.
In \cite{BC1}, Bies and Cie\'slak obtained global-in-time regular and unique solutions with positive temperature,
and in \cite{BC2}, they showed that these solutions converge to an equilibrium; a rate of convergence has recently been derived in \cite{thermorate}.
Multidimensional versions on tori and on bounded domains have been treated in \cite{BiesEtAlMultidimensional2026} and \cite{BiesDomainsBoundary2025}, respectively,
where global solutions are obtained under certain smallness conditions.

Moreover, Winkler recently developed a solution theory for rough initial data, $D \equiv 1$ and nonlinear $f$ with bounded derivative:
Global weak solutions for initial data merely compatible with the energy and the entropy have been constructed in \cite{WinklerRoughSolutions2026},
and well-posedness as well as large-time stabilization in rough-data frameworks have been obtained in \cite{WinklerSimpleModel2026}, \cite{WinklerLargeTimeStabilization2026}.

\paragraph{Assumptions.}
As in real materials both the heat conductivity and the thermal stress depend on the temperature in a nonlinear way,
it is natural to ask whether the large-data theory of \cite{BC1}, \cite{BC2} persists for nonlinear $D$ and $f$.
This is not clear a priori, as the functional underlying \cite{BC1}, \cite{BC2} relies on a cancellation which is lost for general $D$ and $f$ (see below).
We answer this question affirmatively, also for possibly superlinear $f$.
Throughout, we assume that
\begin{align}
  & f \in C^1([0, \infty)) \cap C^2((0, \infty)) \text{ with } f(0) = 0 \text{ and } 0 < f'(s) \le \kf (s+1)^{\alpha-1} \text{ for all } s \in (0, \infty), \label{confp} \\
  & D \in C^2((0, \infty)) \text{ with } D(s) \ge k_D (s+1)^{m-1} \text{ for all } s \in (0, \infty), \label{conD} \\
  & \kf, k_D > 0 \text{ and } m, \alpha \in \R \text{ with } \alpha \ge m, \label{conmalpha}
\end{align}
and that the growth exponents $m$ and $\alpha$ are such that
\begin{align}\label{conalpha}
  m > 0
  \quad \text{and} \quad
  \alpha < m + \frac12.
\end{align}
The condition $\alpha \ge m$ in \eqref{conmalpha} is no restriction, as \eqref{confp} remains valid if $\alpha$ is enlarged;
the crucial conditions are those in \eqref{conalpha}.
In particular, $f$ is positive and increasing in $(0, \infty)$, and as $\alpha \ge m > 0$, $f(0) = 0$ and \eqref{confp} imply
\begin{align}\label{conf}
  0 \le f(s) \le \frac{\kf}{\alpha} (s+1)^{\alpha} \qquad \text{for all } s \in [0, \infty).
\end{align}

\begin{rem}\label{rem:D}
  \begin{enumerate}
    \item
      The assumptions \eqref{confp}--\eqref{conalpha} generalize the prototypical choices $D(s) = (s+1)^{m-1}$ with $m > 0$
      and $f(s) = s^\alpha$ with $\alpha \ge 1$ or $f(s) = s (s+1)^{\alpha-1}$ with $\alpha > 0$.
      For linear diffusion, $D \equiv 1$, we may take $m = 1$, so that \eqref{conalpha} reduces to $\alpha < \frac32$,
      which includes the setting of \cite{BC1}, \cite{BC2}, that is, $D \equiv 1$ and $f(s) = \mu s$ with $\mu > 0$.
      Degenerate diffusivities such as $D(s) = s^{m-1}$ with $m > 1$ are not covered.
    \item
      Temperature-dependent heat capacities can be included:
      If the second equation in \eqref{eqf} is replaced by $(\Gamma(\theta))_t - (D(\theta) \theta_x)_x = -f(\theta) u_{xt}$,
      where the internal energy $\Gamma \in C^1([0, \infty)) \cap C^3((0, \infty))$ (whose derivative $\Gamma'$ is the heat capacity) satisfies $\Gamma(0) = 0$, $\Gamma' > 0$ in $[0, \infty)$ and $\Gamma(s) \to \infty$ as $s \to \infty$,
      then $\Theta \defs \Gamma(\theta)$ solves \eqref{eqf} with $f$ and $D$ replaced by $f \circ \Gamma^{-1}$ and $\frac{D}{\Gamma'} \circ \Gamma^{-1}$.
      If $\Gamma'(s)$ is comparable to $(s+1)^{\gamma-1}$ for some $\gamma > 0$, these functions satisfy \eqref{confp}--\eqref{conmalpha} with $\alpha$ and $m$ replaced by $\frac\alpha\gamma$ and $\frac m\gamma$,
      so that \eqref{conalpha} becomes $m > 0$ and $\alpha < m + \frac\gamma2$.
      For instance, for metals well above their Debye temperature, the heat capacity is approximately of the form $\Gamma'(s) = c_0 + c_1 s$ (cf.\ \cite{AshcroftMerminSolidState1976}), that is, $\gamma = 2$.
      Moreover, the low-temperature model in \cite[Section~3.2.2]{CMT}, that is, $\Gamma'(s) = 1 + \bar \alpha s^{\bar \alpha - 1}$ with $\bar \alpha > 1$, $D(s) = 1 + s^\beta$ with $\beta > 0$ and $f(s) = \mu s$ with $\mu > 0$,
      is covered (with $\gamma = \bar \alpha$ and $\alpha = m = \beta + 1$).
  \end{enumerate}
\end{rem}

\paragraph{Global existence.}
We first derive upper and lower bounds for the temperature from the energy and the entropy.
The upper bound is obtained by means of a Moser-type iteration which relies solely on the uniform-in-time bounds for $u_t$ in $L^2$ and for $\theta$ in $L^1$ provided by \eqref{eq:main:energy}.
The conditions in \eqref{conalpha} are needed only in the first step of this iteration, where we interpolate with the $L^1$ bound.
A positive lower bound for the temperature then follows by applying the same iteration to $F(\theta)$, whose $L^1$ norm is controlled by the entropy;
here, we use that $F(s) = \int_s^1 \frac{1}{f(\sigma)} \diff\sigma \to \infty$ as $s \searrow 0$ due to $f(0) = 0$ and $f \in C^1([0, \infty))$.

Given these bounds, which control $D$, $f$ and their derivatives on the range of $\theta$, estimates for higher derivatives on finite time intervals are comparatively straightforward:
The function $w \defs \int_1^\theta D(\sigma) \diff\sigma$ solves $w_t = D(\theta) (w_{xx} - f(\theta) u_{xt})$,
and the time derivative of $\iab w_x^2 + \iab u_{xt}^2 + \iab u_{xx}^2$ can be estimated by this functional times $C (1 + \iab w_x^2)$,
where $\iab w_x^2$ is integrable in time due to the bounds for $\theta$ and the entropy (cf.\ \eqref{eq:ex:entropy_bound} below).
The resulting bounds may grow exponentially in time, but would suffice for global existence.
(We do not pursue this route, however: Instead, in Section~\ref{sec:apriori}, we directly derive bounds which are uniform in time;
these imply global existence as well and are needed for Theorem~\ref{th:asymptotics} below.)
The following theorem is our first main result.
\begin{tw}\label{th:main}
  Suppose \eqref{confp}--\eqref{conalpha} and let
  \begin{align}\label{eq:main:init}
    u_0 \in H^2(a, b) \cap \habo, \quad
    v_0 \in \habo
    \quad \text{and} \quad
    \theta_0 \in \hab
    \text{ with } \theta_0 > 0 \text{ in } [a, b].
  \end{align}
  Then there exists exactly one pair $(u, \theta)$ of functions with $\theta > 0$ in $[a, b] \times [0, \infty)$ and
  \begin{align}\label{eq:main:reg}
    \begin{cases}
      u \in L^\infty_{\loc}([0, \infty); H^2(a, b) \cap \habo) \cap C^0([0, \infty); \habo), \\
      u_t \in L^\infty_{\loc}([0, \infty); \habo) \cap C^0([0, \infty); \lab2), \quad
      u_{tt} \in L^\infty_{\loc}([0, \infty); \lab2), \\
      \theta \in L^2_{\loc}([0, \infty); H^2(a, b)) \cap C^0([0, \infty); \hab), \\
      \theta_t \in L^2_{\loc}([0, \infty); \lab2)
    \end{cases}
  \end{align}
  which is a strong solution of \eqref{eqf}, that is, the differential equations hold a.e.\ in $(a, b) \times (0, \infty)$,
  $\theta_x(\cdot, t) = 0$ on $\{a, b\}$ for a.e.\ $t \in (0, \infty)$
  and the initial conditions are attained by the continuous representatives.
  Moreover:
  \begin{enumerate}
    \item\label{th:main:i}
      There are $k_\theta, K_\theta > 0$ such that $k_\theta \le \theta \le K_\theta$ in $[a, b] \times [0, \infty)$.
    \item\label{th:main:ii}
      The energy identity \eqref{eq:main:energy} holds for all $t \in [0, \infty)$.
    \item\label{th:main:iii}
      The entropy-type functional $- \iab F(\theta(\cdot, t))$, where $F(s) \defs \int_s^1 \frac{1}{f(\sigma)} \diff\sigma$ for $s \in (0, \infty)$, is nondecreasing in $t \in [0, \infty)$;
      in fact, even the entropy identity \eqref{eq:ex:entropy} below holds.
    \item\label{th:main:iv}
      The solution depends continuously on the initial data:
      Differences of solutions in $\habo \times \lab2 \times \lab2$ are controlled by those of the initial data, locally uniformly in time
      (cf.\ \propitemref{prop:existence}{prop:existence:v} for a precise statement).
  \end{enumerate}
\end{tw}

\paragraph{Large-time behaviour.}
As $- \iab F(\theta)$ is nondecreasing and bounded, its time derivative, which controls $\iab \theta_x^2$, is integrable in time (cf.\ \eqref{eq:ex:entropy_bound} below),
so that the temperature can be expected to become spatially homogeneous as $t \to \infty$.
Via the thermal coupling, the mechanical part should then be damped as well, so that the string comes to rest,
and by the energy identity \eqref{eq:main:energy}, the limit temperature should be determined by the initial energy.
This is in line with the stabilization results for small perturbations of equilibria in the full nonlinear thermoelastic equations mentioned above
and with \cite{BC2} for \eqref{eqf} with $D \equiv 1$ and linear $f$.
For multidimensional versions of the latter, we refer to \cite{BiesEtAlMultidimensional2026} and \cite{BiesDomainsBoundary2025};
there, the divergence-free part of the displacement does not decay in general (cf.\ also \cite{Bies}).
For $D \equiv 1$, at most linearly growing $f$ and considerably rougher initial data,
Winkler has shown that $u(\cdot, t) \to 0$ and $\theta(\cdot, t) \to \theta_\infty$ in $\lab\infty$ (the latter outside a null set of times) for some constant $\theta_\infty > 0$ (\cite{WinklerLargeTimeStabilization2026});
there, however, $\theta_\infty$ is not identified, and the convergences are too weak to do so by means of the energy identity.

Passing to the limit in the energy identity \eqref{eq:main:energy} and in the coupling term $f(\theta) u_{xt}$ requires compactness in sufficiently strong topologies,
and thus bounds for higher derivatives which are uniform in time.
For $D \equiv 1$ and linear $f$, such bounds have been obtained in \cite{BC1} by means of the functional $\iab \frac{\theta_x^2}{\theta} + \iab u_{xt}^2 + \iab u_{xx}^2$,
in whose time derivative the critical terms cancel (see also \cite{BiesEtAlMultidimensional2026}, \cite{BiesDomainsBoundary2025}).
The natural generalization is $A \iab \psi_x^2 + \iab u_{xt}^2 + \iab u_{xx}^2$ with $A > 0$ and $\psi \defs \Sigma(\theta)$, where $\Sigma' = \frac{D}{\sqrt{\cdot}}$,
but in general, the cancellation is lost for every constant coefficient $A$.
Instead, we let $A$ depend on time through the spatial mean $\ol \psi$ of $\psi$ (see Section~\ref{sec:apriori} for details)
and control the time derivative of $A$ by means of the entropy.
This yields uniform-in-time bounds and eventually our second main result.
\begin{tw}\label{th:asymptotics}
  Suppose \eqref{confp}--\eqref{conalpha} and \eqref{eq:main:init}, and let $(u, \theta)$ be the solution given by Theorem~\ref{th:main}.
  \begin{enumerate}
    \item\label{th:asymptotics:i}
      The solution is bounded uniformly in time, that is,
      \begin{align*}
        \begin{cases}
          u \in L^\infty(0, \infty; H^2(a, b)), \quad
          u_t \in L^\infty(0, \infty; \hab), \quad
          u_{tt} \in L^\infty(0, \infty; \lab2), \\
          \theta \in L^\infty(0, \infty; \hab), \quad
          \theta_x, \theta_{xx} \in L^2((a, b) \times (0, \infty))
          \quad \text{and} \quad
          \sup_{t \ge 0} \int_t^{t+1} \iab \theta_t^2 < \infty.
        \end{cases}
      \end{align*}
    \item\label{th:asymptotics:ii}
      With
      \begin{align}\label{eq:def_theta_infty}
        \theta_\infty \defs \frac{1}{b-a} \left( \frac12 \iab v_0^2 + \frac12 \iab u_{0, x}^2 + \iab \theta_0 \right),
      \end{align}
      we have, as $t \to \infty$,
      \begin{align}\label{eq:asy:statement}
        u(\cdot, t) \to 0 \text{ in } C^1([a, b]), \quad
        u_t(\cdot, t) \to 0 \text{ in } C^0([a, b])
        \quad \text{and} \quad
        \theta(\cdot, t) \to \theta_\infty \text{ in } \hab.
      \end{align}
  \end{enumerate}
\end{tw}
That is, the expected behaviour indeed occurs: The string comes to rest in its flat position, and the temperature becomes spatially homogeneous,
with the limit temperature $\theta_\infty$ being determined by conservation of energy and independent of $D$ and $f$.

\paragraph{Plan of the paper.}
In Section~\ref{sec:moser}, we derive $L^p$ and $L^\infty$ bounds for subsolutions of a class of parabolic equations, relying only on the quantities controlled by the energy.
Section~\ref{sec:approx} introduces a half-Galerkin approximation and contains the global existence, uniqueness and stability of approximate solutions,
and in Section~\ref{sec:bounds}, we show that the temperatures of these solutions are uniformly bounded from above and below by positive constants.
Section~\ref{sec:apriori} is devoted to the uniform-in-time higher-order estimates.
Finally, we pass to the limit and prove Theorem~\ref{th:main} in Section~\ref{sec:existence}, and we prove Theorem~\ref{th:asymptotics} in Section~\ref{sec:asymptotics}.

\section{The Moser iteration}\label{sec:moser}
In this section, we derive upper bounds for nonnegative subsolutions of certain parabolic equations
which only rely on an $L^\infty(0, T; \lab2)$ bound for the coefficient function $v$ in the source term (which will be $\pm u_t$)
and an $L^\infty(0, T; \lab1)$ bound for the subsolution itself.
These bounds will be used to show global existence of approximate solutions in Proposition~\ref{prop:approx}
and then to derive $n$-independent bounds: for $\theta$ in Lemma~\ref{lm:upper} and for $z = \int_\theta^M \frac{1}{f(s)} \ds$ in Lemma~\ref{lm:lower}.
Iterations of this type go back to Moser (\cite{MoserNewProofGiorgi1960}); for a version for parabolic equations similar to the one used here, see \cite{AlikakosBoundsSolutionsReactiondiffusion1979}.

The results of this section concern constants
\begin{align}\label{eq:moser:alpha}
  k_{D_\varphi}, K_\chi > 0, \quad
  K_v, K_\varphi, K_0 \ge 0
  \quad \text{and} \quad
  m, \alpha \in \R \text{ with } 0 < m \le \alpha < m + \frac12,
\end{align}
and, for $T \in (0, \infty]$, functions
\begin{align}\label{eq:moser:reg}
  \begin{cases}
    \varphi \in C^0([a, b] \times [0, T)) \cap C^{2, 1}([a, b] \times (0, T)), \\
    v \in C^0([a, b] \times [0, T)) \text{ with } v_x \in C^0([a, b] \times (0, T)), \\
    D_\varphi \in C^0([a, b] \times (0, T)) \text{ with } (D_\varphi)_x \in C^0([a, b] \times (0, T))
    \quad \text{and} \quad
    \chi \in C^1([0, \infty))
  \end{cases}
\end{align}
such that $\varphi \ge 0$ in $[a, b] \times [0, T)$,
\begin{align}\label{eq:moser:eq}
  \begin{cases}
    \varphi_t \le \big(D_\varphi(x, t) \varphi_x\big)_x - \chi(\varphi) v_x(x, t), & \text{for } (x, t) \in (a, b) \times (0, T), \\
    \varphi_x = v = 0,                              & \text{on } \{a, b\} \times (0, T),
  \end{cases}
\end{align}
as well as
\begin{align}\label{eq:moser:Ag}
  \begin{cases}
    D_\varphi \ge k_{D_\varphi} (\varphi+1)^{m-1} & \text{in } (a, b) \times (0, T), \\
    |\chi(s)| \le K_\chi (s+1)^\alpha \text{ and } |\chi'(s)| \le K_\chi (s+1)^{\alpha-1} & \text{for all } s \ge 0,
  \end{cases}
\end{align}
and
\begin{align}\label{eq:moser:K}
  \sup_{t \in (0, T)} \|v(\cdot, t)\|_{\lab2} \le K_v, \quad
  \sup_{t \in (0, T)} \|\varphi(\cdot, t)\|_{\lab1} \le K_\varphi
  \quad \text{and} \quad
  \|\varphi_0\|_{\lab\infty} \le K_0,
\end{align}
where $\varphi_0 \defs \varphi(\cdot, 0)$.

We will make use of the Gagliardo--Nirenberg inequality, also for exponents smaller than $1$;
here and below, we write $\|w\|_{\lab r} \defs (\iab |w|^r)^{\frac1r}$ also for $r \in (0, 1)$.
\begin{lem}\label{lm:gn}
  Let $r \in (0, 2]$. Then there is $C > 0$ such that
  \begin{align}\label{eq:gn:statement}
          \|w\|_{\lab\infty}
    \le C \|w_x\|_{\lab2}^{\frac{2}{2+r}} \|w\|_{\lab r}^{\frac{r}{2+r}}
        + C \|w\|_{\lab r}
    \qquad \text{for all } w \in \hab.
  \end{align}
\end{lem}
\begin{proof}
  For $r \in [1, 2]$, this is a special case of the Gagliardo--Nirenberg inequality (cf.\ \cite{NirenbergEllipticPDE1959}).
  For $r \in (0, 1)$, we denote the constant for $r = 1$ by $c_1$ and
  combine \eqref{eq:gn:statement} for $r = 1$ with Hölder's inequality $\|w\|_{\lab1} \le \|w\|_{\lab\infty}^{1-r} \|w\|_{\lab r}^r$ and Young's inequality to obtain
  \begin{align*}
          \|w\|_{\lab\infty}
    &\le  c_1 \|w_x\|_{\lab2}^{\frac23} \|w\|_{\lab\infty}^{\frac{1-r}{3}} \|w\|_{\lab r}^{\frac r3}
          + c_1 \|w\|_{\lab\infty}^{1-r} \|w\|_{\lab r}^r \\
    &\le  \frac12 \|w\|_{\lab\infty}
          + c_2 \|w_x\|_{\lab2}^{\frac{2}{2+r}} \|w\|_{\lab r}^{\frac{r}{2+r}}
          + c_2 \|w\|_{\lab r}
    \qquad \text{for all } w \in \hab
  \end{align*}
  and some $c_2 > 0$.
\end{proof}

Let us briefly describe the strategy.
Testing \eqref{eq:moser:eq} with $(\varphi+1)^{p-1}$, the diffusion term yields a dissipative term $\iab w_x^2$ for $w \defs (\varphi+1)^{\frac{p+m-1}{2}}$,
while, after an integration by parts, the source term can be estimated by $\|v\|_{\lab2} \|w\|_{\lab\infty}^{q} \|w_x\|_{\lab2}$ for some $q > 0$.
Interpolating $\|w\|_{\lab\infty}$ between $\|w_x\|_{\lab2}$ and $\iab (\varphi+1)^\sigma$ for some $\sigma < p$ by means of the Gagliardo--Nirenberg inequality,
we obtain an $L^p$ bound for $\varphi$ in terms of an $L^\sigma$ bound, provided that the arising powers of $\|w_x\|_{\lab2}$ are smaller than $2$.
For $\sigma = 1$, that is, when starting from the $L^1$ bound in \eqref{eq:moser:K}, this is exactly the case if $\alpha < m + \frac12$ (and $m > 0$),
which yields $L^p$ bounds for all finite $p$ (Lemma~\ref{lm:lp}).
For the $L^\infty$ bound (Lemma~\ref{lm:moser}), we then iterate this procedure with exponents growing geometrically, keeping track of the dependence of all constants on $p$.

Both of these arguments rest on the following two ingredients:
an elementary consequence of Young's inequality for differential inequalities (Lemma~\ref{lm:ode}),
and a differential inequality for $\iab (\varphi+1)^p$ obtained by testing \eqref{eq:moser:eq} (Lemma~\ref{lm:lp_test}).
\begin{lem}\label{lm:ode}
  Let $T \in (0, \infty]$, $c > 0$, $\gamma_1, \gamma_2 \in (0, 2)$ and $A_1, A_2, B_1, B_2 \ge 0$.
  Suppose that $y \in C^0([0, T)) \cap C^1((0, T))$ and $\zeta \colon (0, T) \to [0, \infty)$ satisfy
  \begin{align}\label{eq:ode:ass}
    \ddt y + c \zeta^2 \le A_1 \zeta^{\gamma_1} + A_2 \zeta
    \quad \text{and} \quad
    y \le B_1 \zeta^{\gamma_2} + B_2
    \qquad \text{in } (0, T).
  \end{align}
  Then
  \begin{align}\label{eq:ode:statement}
    y \le \max\left\{ y(0),
      \left(\frac4c\right)^{\frac{\gamma_1}{2-\gamma_1}} A_1^{\frac{2}{2-\gamma_1}}
      + \frac4c A_2^2
      + \left(\frac2c\right)^{\frac{\gamma_2}{2-\gamma_2}} B_1^{\frac{2}{2-\gamma_2}}
      + B_2
    \right\}
    \qquad \text{in } (0, T).
  \end{align}
\end{lem}
\begin{proof}
  For $\gamma \in (0, 2)$, $\eps > 0$ and $\zeta, A \ge 0$, Young's inequality with exponents $\frac2\gamma$ and $\frac{2}{2-\gamma}$ gives
  $A \zeta^\gamma = (\eps \zeta^2)^{\frac\gamma2} \cdot \eps^{-\frac\gamma2} A \le \eps \zeta^2 + \eps^{-\frac{\gamma}{2-\gamma}} A^{\frac{2}{2-\gamma}}$.
  Applying this with $\eps = \frac c4$ to both terms on the right-hand side of the first inequality in \eqref{eq:ode:ass}
  and with $\eps = \frac c2$ to the second inequality in \eqref{eq:ode:ass}, we obtain
  \begin{align*}
    \ddt y + \frac c2 \zeta^2 \le \left(\frac4c\right)^{\frac{\gamma_1}{2-\gamma_1}} A_1^{\frac{2}{2-\gamma_1}} + \frac4c A_2^2
    \quad \text{and} \quad
    y \le \frac c2 \zeta^2 + \left(\frac2c\right)^{\frac{\gamma_2}{2-\gamma_2}} B_1^{\frac{2}{2-\gamma_2}} + B_2
    \qquad \text{in } (0, T).
  \end{align*}
  Adding these inequalities shows $\ddt y + y \le M$ in $(0, T)$, where $M$ denotes the second entry of the maximum in \eqref{eq:ode:statement}.
  Hence, $y(t) \le \ure^{-t} y(0) + (1 - \ure^{-t}) M \le \max\{y(0), M\}$ for all $t \in (0, T)$.
\end{proof}

For the testing procedure, we set $p_1 \defs \max\{2, 2(1-m)\}$ and note that $p \ge p_1$ implies
\begin{align}\label{eq:moser:p_m}
  \frac p2 \le p + m - 1 \le \max\{1, m\} p.
\end{align}
\begin{lem}\label{lm:lp_test}
  Suppose \eqref{eq:moser:alpha}, let $T \in (0, \infty]$ and $p \ge p_1$, and let $(\varphi, v, D_\varphi, \chi)$ satisfy \eqref{eq:moser:reg}--\eqref{eq:moser:K}.
  Then $w \defs (\varphi+1)^{\frac{p+m-1}{2}}$ and $q_p \defs \frac{p+2\alpha-m-1}{p+m-1}$ satisfy
  \begin{align}\label{eq:lp_test:statement}
          \ddt \iab (\varphi+1)^p + \frac{2 k_{D_\varphi}}{\max\{1, m\}^2} \iab w_x^2
    \le 4 K_\chi K_v \, p \|w\|_{\lab\infty}^{q_p} \|w_x\|_{\lab2}
    \qquad \text{in } (0, T).
  \end{align}
\end{lem}
\begin{proof}
  By \eqref{eq:moser:eq}, integrations by parts and \eqref{eq:moser:Ag},
  \begin{align*}
          \ddt \iab (\varphi+1)^p
    &\le  p \iab (\varphi+1)^{p-1} \big(D_\varphi \varphi_x\big)_x - p \iab (\varphi+1)^{p-1} \chi(\varphi) v_x \\
    &=    - p(p-1) \iab (\varphi+1)^{p-2} D_\varphi \varphi_x^2 \\
    &\pe  + p \iab \big( (p-1) (\varphi+1)^{p-2} \chi(\varphi) + (\varphi+1)^{p-1} \chi'(\varphi) \big) \varphi_x v \\
    &\le  - p(p-1) k_{D_\varphi} \iab (\varphi+1)^{p+m-3} \varphi_x^2
          + p^2 K_\chi \iab (\varphi+1)^{p+\alpha-2} |\varphi_x| |v|
    \qquad \text{in } (0, T).
  \end{align*}
  Since $w_x = \frac{p+m-1}{2} (\varphi+1)^{\frac{p+m-3}{2}} \varphi_x$, we have
  \begin{align*}
    (\varphi+1)^{p+m-3} \varphi_x^2 &= \frac{4}{(p+m-1)^2} w_x^2
    \shortintertext{and}
    (\varphi+1)^{p+\alpha-2} |\varphi_x| &= \frac{2}{p+m-1} (\varphi+1)^{\frac{p+2\alpha-m-1}{2}} |w_x| = \frac{2}{p+m-1} w^{q_p} |w_x|.
  \end{align*}
  Thus, \eqref{eq:lp_test:statement} follows from $p - 1 \ge \frac p2$, \eqref{eq:moser:p_m}, Hölder's inequality and \eqref{eq:moser:K}.
\end{proof}

Combining Lemma~\ref{lm:lp_test} with Lemma~\ref{lm:gn} for $r = \frac{2}{p+m-1}$, that is, interpolating with the $L^1$ bound in \eqref{eq:moser:K},
and Lemma~\ref{lm:ode} yields $L^p$ bounds for all finite $p$.
\begin{lem}\label{lm:lp}
  Suppose \eqref{eq:moser:alpha} and let $p \in [1, \infty)$.
  Then there is $C > 0$ such that for all $T \in (0, \infty]$ and all $(\varphi, v, D_\varphi, \chi)$ satisfying \eqref{eq:moser:reg}--\eqref{eq:moser:K},
  \begin{align}\label{eq:lp:statement}
    \iab (\varphi+1)^p(\cdot, t) \le C
    \qquad \text{for all } t \in (0, T).
  \end{align}
\end{lem}
\begin{proof}
  By Hölder's inequality, we may assume $p \ge p_1$.
  We fix $T \in (0, \infty]$ and $(\varphi, v, D_\varphi, \chi)$ satisfying \eqref{eq:moser:reg}--\eqref{eq:moser:K};
  all constants below only depend on $p$, the quantities in \eqref{eq:moser:alpha} and $b-a$.
  We let $w$ and $q_p$ be as in Lemma~\ref{lm:lp_test} and set $r \defs \frac{2}{p+m-1}$, which belongs to $(0, 2]$ by \eqref{eq:moser:p_m}.
  As $\|w\|_{\lab r}^r = \iab (\varphi+1) \le K_\varphi + b - a$ in $(0, T)$ by \eqref{eq:moser:K} and $\frac{2}{2+r} = \frac{p+m-1}{p+m}$,
  Lemma~\ref{lm:gn} provides $c_1 \ge 1$ such that $\|w\|_{\lab\infty} \le c_1 (\|w_x\|_{\lab2}^{\frac{p+m-1}{p+m}} + 1)$ in $(0, T)$.
  Taking this to the powers $q_p$ and $\frac{2p}{p+m-1}$ and using $(s_1 + s_2)^\gamma \le 2^\gamma (s_1^\gamma + s_2^\gamma)$ for $s_1, s_2 \ge 0$ and $\gamma > 0$, we obtain
  \begin{align*}
    \|w\|_{\lab\infty}^{q_p} &\le (2c_1)^{q_p} \left( \|w_x\|_{\lab2}^{\gamma_1 - 1} + 1 \right)
    \shortintertext{and}
    \iab (\varphi+1)^p \le (b-a) \|w\|_{\lab\infty}^{\frac{2p}{p+m-1}} &\le (b-a) (2c_1)^{\frac{2p}{p+m-1}} \left( \|w_x\|_{\lab2}^{\gamma_2} + 1 \right)
  \end{align*}
  in $(0, T)$, where
  \begin{align*}
    \gamma_1 \defs 1 + \frac{p+2\alpha-m-1}{p+m}
    \quad \text{and} \quad
    \gamma_2 \defs \frac{2p}{p+m}.
  \end{align*}
  Together with Lemma~\ref{lm:lp_test}, this shows that \eqref{eq:ode:ass} holds for
  $y \defs \iab (\varphi+1)^p$, $\zeta \defs \|w_x\|_{\lab2}$, these $\gamma_1$ and $\gamma_2$ and some $c, A_1, A_2, B_1, B_2 > 0$.
  Here, $\gamma_1 < 2$ is equivalent to $\alpha < m + \frac12$ and $\gamma_2 < 2$ is equivalent to $m > 0$.
  Since $y(0) \le (b-a) (K_0 + 1)^p$ by \eqref{eq:moser:K}, Lemma~\ref{lm:ode} implies \eqref{eq:lp:statement}.
\end{proof}

For an $L^\infty$ bound, we iterate Lemma~\ref{lm:lp_test}.
In the $k$-th step, we choose $p = \sigma_{k+1}$ such that the function $w$ therein equals $(\varphi+1)^{\sigma_k}$.
Then $\|w\|_{\lab1} = \iab (\varphi+1)^{\sigma_k}$ is controlled by the previous step, so that we may use Lemma~\ref{lm:gn} with $r = 1$.
As the exponents $\sigma_k$ can be chosen large compared to $\alpha - m$, the arising powers of $\|w_x\|_{\lab2}$ are then smaller than $2$ for any $\alpha \ge m$;
that is, the condition $\alpha < m + \frac12$ in \eqref{eq:moser:alpha} only enters through Lemma~\ref{lm:lp}, which provides the starting point of the iteration.
\begin{lem}\label{lm:moser}
  Suppose \eqref{eq:moser:alpha}.
  Then there is $C > 0$ such that for all $T \in (0, \infty]$ and all $(\varphi, v, D_\varphi, \chi)$ satisfying \eqref{eq:moser:reg}--\eqref{eq:moser:K},
  \begin{align}\label{eq:moser:statement}
    \varphi \le C
    \qquad \text{in } (a, b) \times (0, T).
  \end{align}
\end{lem}
\begin{proof}
  We fix $T \in (0, \infty]$ and $(\varphi, v, D_\varphi, \chi)$ satisfying \eqref{eq:moser:reg}--\eqref{eq:moser:K};
  again, all constants below only depend on the quantities in \eqref{eq:moser:alpha} and $b-a$.

  \emph{Step 1: Choice of exponents.}
  We set $p_2 \defs \max\{3, 2m, 2|1-m|, 4(\alpha-m)\}$ and
  \begin{align*}
    \sigma_0 \defs p_2, \quad
    \sigma_{k+1} \defs 2\sigma_k - m + 1, \quad
    Z_k \defs \max\left\{1, \sup_{t \in (0, T)} \iab (\varphi+1)^{\sigma_k}(\cdot, t) \right\}
    \qquad \text{for } k \in \no,
  \end{align*}
  where $Z_k$ is finite by Lemma~\ref{lm:lp}.
  As $p_2 \ge 2m$, an induction shows $\sigma_{k+1} \ge \frac32 \sigma_k$ and hence $\sigma_k \ge (\frac32)^k p_2 \ge p_2$ for all $k \in \no$.
  We abbreviate
  \begin{align}\label{eq:moser:eps_mu}
    \eps_k \defs \frac{\alpha-m}{\sigma_k}
    \quad \text{and} \quad
    \mu_k \defs \frac{m-1}{\sigma_k}
    \qquad \text{for } k \in \no.
  \end{align}
  By the choice of $p_2$ and \eqref{eq:moser:alpha}, $\eps_k \in [0, \frac14]$ and $\mu_k \in [-\frac12, \frac12]$,
  so that $\frac{\sigma_{k+1}}{\sigma_k} = 2 - \mu_k \in [\frac32, \frac52]$ for all $k \in \no$.
  Moreover, $\sigma_{k+1} \ge p_2 \ge p_1$ and $\frac{\sigma_{k+1}+m-1}{2} = \sigma_k$,
  so that Lemma~\ref{lm:lp_test} is applicable with $p = \sigma_{k+1}$, the function $w$ therein is $w_k \defs (\varphi+1)^{\sigma_k}$,
  and $q_{\sigma_{k+1}} = 1 + \eps_k \in [1, \frac54]$.

  \emph{Step 2: One iteration step.}
  Let $k \in \no$, and let $c_1 \ge 1$ be the constant in Lemma~\ref{lm:gn} for $r = 1$.
  As $\|w_k\|_{\lab1} = \iab (\varphi+1)^{\sigma_k} \le Z_k$ in $(0, T)$, Lemma~\ref{lm:gn} gives
  $\|w_k\|_{\lab\infty} \le c_1 (\|w_{k, x}\|_{\lab2}^{\frac23} Z_k^{\frac13} + Z_k)$ in $(0, T)$.
  Taking this to the powers $1 + \eps_k \le \frac54$ and $\frac{\sigma_{k+1}}{\sigma_k} \le \frac52$ (with $\eps_k$ as in \eqref{eq:moser:eps_mu}), we obtain
  \begin{align*}
    \|w_k\|_{\lab\infty}^{1+\eps_k} &\le (2c_1)^{\frac54} \left( \|w_{k, x}\|_{\lab2}^{\frac{2(1+\eps_k)}{3}} Z_k^{\frac{1+\eps_k}{3}} + Z_k^{1+\eps_k} \right)
    \shortintertext{and}
    \iab (\varphi+1)^{\sigma_{k+1}} \le (b-a) \|w_k\|_{\lab\infty}^{\frac{\sigma_{k+1}}{\sigma_k}} &\le (b-a) (2c_1)^{\frac52} \left( \|w_{k, x}\|_{\lab2}^{\frac{2\sigma_{k+1}}{3\sigma_k}} Z_k^{\frac{\sigma_{k+1}}{3\sigma_k}} + Z_k^{\frac{\sigma_{k+1}}{\sigma_k}} \right)
  \end{align*}
  in $(0, T)$.
  Together with Lemma~\ref{lm:lp_test} (applied to $p = \sigma_{k+1}$), we see that \eqref{eq:ode:ass} holds for
  $y \defs \iab (\varphi+1)^{\sigma_{k+1}}$, $\zeta \defs \|w_{k, x}\|_{\lab2}$, $c \defs \frac{2 k_{D_\varphi}}{\max\{1, m\}^2}$,
  \begin{align*}
    &\gamma_1 \defs 1 + \frac{2(1+\eps_k)}{3} \le \frac{11}{6}, \quad
    \gamma_2 \defs \frac{2\sigma_{k+1}}{3\sigma_k} \le \frac53, \\
    &A_1 \defs c_2 \sigma_{k+1} Z_k^{\frac{1+\eps_k}{3}}, \quad
    A_2 \defs c_2 \sigma_{k+1} Z_k^{1+\eps_k}, \quad
    B_1 \defs c_3 Z_k^{\frac{\sigma_{k+1}}{3\sigma_k}}, \quad
    B_2 \defs c_3 Z_k^{\frac{\sigma_{k+1}}{\sigma_k}},
  \end{align*}
  where $c_2 \defs 4 K_\chi K_v (2c_1)^{\frac54}$ and $c_3 \defs (b-a) (2c_1)^{\frac52}$.
  As $\frac{2}{2-\gamma_1} = \frac{6}{1-2\eps_k} \le 12$, $\frac{2}{2-\gamma_2} \le 6$ and $Z_k \ge 1$, Lemma~\ref{lm:ode} and $\iab (\varphi_0+1)^{\sigma_{k+1}} \le (b-a) (K_0 + 1)^{\sigma_{k+1}}$ yield $c_4 \ge \max\{1, b-a\}$ independent of $k$ such that
  \begin{align}\label{eq:moser:Z_rec_E}
    Z_{k+1} \le \max\left\{ 1, (b-a) (K_0 + 1)^{\sigma_{k+1}}, c_4 \sigma_{k+1}^{12} Z_k^{E_k} \right\},
  \end{align}
  where
  \begin{align*}
    E_k \defs \max\left\{ \frac{2(1+\eps_k)}{1-2\eps_k}, 2(1+\eps_k), \frac{\sigma_{k+1}}{3\sigma_k - \sigma_{k+1}}, \frac{\sigma_{k+1}}{\sigma_k} \right\}.
  \end{align*}
  Here, the four entries of $E_k$ are the exponents of $Z_k$ in $A_1^{\frac{2}{2-\gamma_1}}$, $A_2^2$, $B_1^{\frac{2}{2-\gamma_2}}$ and $B_2$, respectively.
  Using $\frac{\sigma_{k+1}}{\sigma_k} = 2 - \mu_k$ (with $\mu_k$ as in \eqref{eq:moser:eps_mu}), $\frac{\sigma_k}{3\sigma_k - \sigma_{k+1}} = \frac{1}{1+\mu_k}$ as well as
  $1 + s \le \ure^s$ and $\frac{1}{1-s} \le \ure^{2s}$ for $s \in [0, \frac12]$, we can estimate each entry divided by $\frac{\sigma_{k+1}}{\sigma_k}$ by $\ure^{5 \eps_k + 2 |\mu_k|}$.
  Hence, \eqref{eq:moser:Z_rec_E} implies
  \begin{align}\label{eq:moser:Z_rec}
    Z_{k+1} \le \max\left\{ 1, (b-a) (K_0 + 1)^{\sigma_{k+1}}, c_4 \sigma_{k+1}^{12} Z_k^{\frac{\sigma_{k+1}}{\sigma_k} \ure^{\frac{c_5}{\sigma_k}}} \right\}
    \qquad \text{for all } k \in \no,
  \end{align}
  where $c_5 \defs 5(\alpha-m) + 2|m-1|$.

  \emph{Step 3: Iteration.}
  For $k \in \no$, we set
  \begin{align*}
    \beta_k \defs \ln \max\left\{K_0 + 1, Z_k^{\frac1{\sigma_k}}\right\} \ge 0
    \quad \text{and} \quad
    d_k \defs \frac{\ln c_4 + 12 \ln \sigma_{k+1}}{\sigma_{k+1}} \ge 0.
  \end{align*}
  Taking \eqref{eq:moser:Z_rec} to the power $\frac{1}{\sigma_{k+1}}$ and noting that $\ure^{d_k} = (c_4 \sigma_{k+1}^{12})^{\frac{1}{\sigma_{k+1}}} \ge \max\{1, (b-a)^{\frac{1}{\sigma_{k+1}}}\}$ (as $c_4 \ge \max\{1, b-a\}$),
  we obtain
  \begin{align*}
          \ure^{\beta_{k+1}}
    \le   \max\left\{ K_0 + 1,\ 1,\ (b-a)^{\frac{1}{\sigma_{k+1}}} (K_0 + 1),\ \ure^{d_k} \Big( Z_k^{\frac{1}{\sigma_k}} \Big)^{\ure^{\frac{c_5}{\sigma_k}}} \right\}
    \le   \ure^{d_k} \Big( \ure^{\beta_k} \Big)^{\ure^{\frac{c_5}{\sigma_k}}},
  \end{align*}
  where in the last step we used that $\ure^{\beta_k} \ge 1$ bounds both $K_0 + 1$ and $Z_k^{\frac{1}{\sigma_k}}$.
  That is,
  \begin{align}\label{eq:moser:beta_rec}
    \beta_{k+1} \le \ure^{\frac{c_5}{\sigma_k}} \beta_k + d_k
    \qquad \text{for all } k \in \no.
  \end{align}
  By induction, \eqref{eq:moser:beta_rec} implies
  \begin{align}\label{eq:moser:beta_ind}
    \beta_k \le \exp\left( \sum_{j=0}^{k-1} \frac{c_5}{\sigma_j} \right) \left( \beta_0 + \sum_{j=0}^{k-1} d_j \right)
    \qquad \text{for all } k \in \N:
  \end{align}
  For $k = 1$, this follows from \eqref{eq:moser:beta_rec} (with $k = 0$) and $d_0 \le \ure^{\frac{c_5}{\sigma_0}} d_0$,
  and if \eqref{eq:moser:beta_ind} holds for some $k \in \N$, then \eqref{eq:moser:beta_rec} and $\exp(\sum_{j=0}^k \frac{c_5}{\sigma_j}) \ge 1$ give
  \begin{align*}
          \beta_{k+1}
    &\le  \exp\left( \sum_{j=0}^{k} \frac{c_5}{\sigma_j} \right) \left( \beta_0 + \sum_{j=0}^{k-1} d_j \right) + d_k
     \le  \exp\left( \sum_{j=0}^{k} \frac{c_5}{\sigma_j} \right) \left( \beta_0 + \sum_{j=0}^{k} d_j \right).
  \end{align*}
  Since $\sigma_k \ge (\frac32)^k p_2 \ge 3$ for all $k \in \no$ and $s \mapsto \frac{\ln c_4 + 12 \ln s}{s}$ is decreasing on $[\ure, \infty)$, we conclude
  \begin{align*}
          \beta_k
    &\le  \exp\left(\frac{3 c_5}{p_2}\right) \left(\beta_0 + \sum_{j=1}^\infty \frac{\ln c_4 + 12 \ln ((\frac32)^j p_2)}{(\frac32)^j p_2}\right)
     \sfed \bar \beta
  \end{align*}
  for all $k \in \N$ and, trivially, also for $k = 0$.
  Here, $\bar \beta$ only depends on the quantities in \eqref{eq:moser:alpha} and $b-a$,
  as Lemma~\ref{lm:lp} (applied to $p = p_2$) provides $c_6 \ge 1$ with $Z_0 \le c_6$ and hence $\beta_0 \le \ln \max\{K_0 + 1, c_6^{\frac1{p_2}}\}$.
  Therefore, $\|(\varphi+1)(\cdot, t)\|_{\lab{\sigma_k}} \le Z_k^{\frac1{\sigma_k}} \le \ure^{\bar \beta}$ for all $t \in (0, T)$ and $k \in \no$,
  so that taking $k \to \infty$ gives \eqref{eq:moser:statement} with $C \defs \ure^{\bar \beta}$.
\end{proof}

\section{Approximation sequence}\label{sec:approx}
Following \cite{CMT} and \cite{BC1}, we construct solutions by a half-Galerkin procedure:
The wave equation is approximated by a Galerkin scheme, while the heat equation is solved exactly.
Throughout this section and the remainder of the paper, we suppose \eqref{confp}--\eqref{conalpha} and fix initial data as in \eqref{eq:main:init},
and we set $\theta_{\min} \defs \min_{[a, b]} \theta_0 > 0$ and $\theta_{\max} \defs \max_{[a, b]} \theta_0$ as well as
\begin{align}\label{eq:def_E0}
  E_0 \defs \frac12 \iab v_0^2 + \frac12 \iab u_{0, x}^2 + \iab \theta_0.
\end{align}
Moreover, we equip $\hab$ and $H^2(a, b)$ with the norms given by
$\|w\|_{\hab}^2 \defs \|w\|_{\lab2}^2 + \|w_x\|_{\lab2}^2$ and $\|w\|_{H^2(a, b)}^2 \defs \|w\|_{\hab}^2 + \|w_{xx}\|_{\lab2}^2$,
and $\habo$ with the norm of $\hab$.

For $i \in \N$, we set $e_i(x) \defs \sqrt{\frac{2}{b-a}} \sin\big(\frac{i \pi (x-a)}{b-a}\big)$ for $x \in [a, b]$.
Then $\{e_i\}_{i \in \N}$ is an orthonormal basis of $\lab2$ consisting of eigenfunctions of $-\partial_{xx}$ with homogeneous Dirichlet boundary conditions.
For $n \in \N$, we let
\begin{align*}
  V_n \defs \operatorname{span}\{e_1, \dots, e_n\} \subset C^\infty([a, b])
\end{align*}
and denote by $P_n$ the orthogonal projection in $\lab2$ onto $V_n$.
We note that $\varphi_{xx} \in V_n$ and $\varphi = 0$ on $\{a, b\}$ for all $\varphi \in V_n$,
and that
\begin{align}\label{eq:approx:Pn}
  \|P_n w\|_{\lab2} \le \|w\|_{\lab2}, \quad
  \|(P_n w)_x\|_{\lab2} \le \|w_x\|_{\lab2}, \quad
  \|(P_n w)_{xx}\|_{\lab2} \le \|w_{xx}\|_{\lab2}
\end{align}
for $w \in \lab2$, $w \in \habo$ and $w \in H^2(a, b) \cap \habo$, respectively.

For the temperature, we regularize the initial datum by means of the Neumann heat semigroup $(\ure^{t \Delta})_{t \ge 0}$ on $(a, b)$ and set
\begin{align}\label{eq:approx:theta0}
  \theta_{0, n} \defs \ure^{\frac1n \Delta} \theta_0
  \qquad \text{for } n \in \N.
\end{align}
Then $\theta_{0, n} \in C^\infty([a, b])$ with $\theta_{0, n, x} = 0$ on $\{a, b\}$, and by the maximum principle and well-known properties of the heat semigroup,
\begin{align}\label{eq:approx:theta0_props}
  \theta_{\min} \le \theta_{0, n} \le \theta_{\max}, \quad
  \iab \theta_{0, n} = \iab \theta_0
  \quad \text{and} \quad
  \|\theta_{0, n, x}\|_{\lab2} \le \|\theta_{0, x}\|_{\lab2}
\end{align}
for all $n \in \N$ as well as $\theta_{0, n} \to \theta_0$ in $\hab$ as $n \to \infty$.

\begin{defi}\label{def:approx}
  Let $n \in \N$ and $T \in (0, \infty]$.
  We call $(u_n, \theta_n)$ a \emph{solution of the approximate problem} in $[0, T)$ if
  \begin{align}\label{eq:approx:reg}
    u_n \in C^2([0, T); V_n)
    \quad \text{and} \quad
    \theta_n \in C^{2, 1}([a, b] \times [0, T)),
  \end{align}
  if for every $T' \in (0, T)$ there is $\beta \in (0, 1)$ such that $\theta_n \in C^{2+\beta, 1+\frac\beta2}([a, b] \times [0, T'])$,
  if $\theta_n > 0$ in $[a, b] \times [0, T)$,
  if the wave equation is fulfilled in the Galerkin sense, that is,
  \begin{align}\label{eq:approx:u}
    \iab u_{n, tt}(\cdot, t) \varphi + \iab u_{n, x}(\cdot, t) \varphi_x = \iab f(\theta_n(\cdot, t)) \varphi_x
    \qquad \text{for all } \varphi \in V_n \text{ and all } t \in [0, T),
  \end{align}
  if the heat equation is fulfilled in the classical sense, that is,
  \begin{align}\label{eq:approx:theta}
    \begin{cases}
      \theta_{n, t} = \big(D(\theta_n) \theta_{n, x}\big)_x - f(\theta_n) u_{n, xt}, & \text{in } [a, b] \times [0, T), \\
      \theta_{n, x} = 0,                                                           & \text{on } \{a, b\} \times [0, T),
    \end{cases}
  \end{align}
  and if
  \begin{align}\label{eq:approx:data}
    u_n(\cdot, 0) = P_n u_0, \quad
    u_{n, t}(\cdot, 0) = P_n v_0
    \quad \text{and} \quad
    \theta_n(\cdot, 0) = \theta_{0, n}
    \qquad \text{in } [a, b].
  \end{align}
  If $T = \infty$, we call $(u_n, \theta_n)$ a \emph{global solution of the approximate problem}.
\end{defi}

\begin{rem}\label{rem:approx}
  Let $n \in \N$, $T \in (0, \infty]$ and let $(u_n, \theta_n)$ be a solution of the approximate problem in $[0, T)$.
  \begin{enumerate}
    \item\label{rem:approx:i}
      As $\varphi_{xx} \in V_n$ and $\varphi = 0$ on $\{a, b\}$ for $\varphi \in V_n$, we have $u_{n, xx}(\cdot, t), u_{n, xxt}(\cdot, t) \in V_n$ for $t \in [0, T)$,
      and \eqref{eq:approx:u} is equivalent to
      \begin{align*}
        u_{n, tt} - u_{n, xx} = - P_n \big[ \big(f(\theta_n)\big)_x \big]
        \qquad \text{in } [a, b] \times [0, T).
      \end{align*}
    \item\label{rem:approx:ii}
      By \eqref{conD}, \eqref{confp} and \eqref{conf}, $(\varphi, v, D_\varphi, \chi) \defs (\theta_n, u_{n, t}, D(\theta_n), f)$ fulfils \eqref{eq:moser:reg}--\eqref{eq:moser:Ag}
      (with the same $T$) for $k_{D_\varphi} \defs k_D$ and $K_\chi \defs \kf \max\{1, \frac1\alpha\}$.
    \item\label{rem:approx:iii}
      If $\Phi \in C^2((0, \infty))$, then $w \defs \Phi(\theta_n)$ belongs to $C^{2, 1}([a, b] \times [0, T))$ and satisfies $w_x = 0$ on $\{a, b\} \times [0, T)$,
      and $t \mapsto \iab w_x^2(\cdot, t)$ belongs to $C^1([0, T))$ with $\ddt \iab w_x^2 = -2 \iab w_{xx} w_t$
      (cf.\ \cite[Section~5.9.2, Theorem~3]{Evans}, applied to $w_x \in L^2(0, T'; \habo)$ for $T' \in (0, T)$).
      Moreover, $t \mapsto \iab u_{n, xt}^2(\cdot, t) + \iab u_{n, xx}^2(\cdot, t)$ belongs to $C^1([0, T))$ as $u_n \in C^2([0, T); V_n)$.
  \end{enumerate}
\end{rem}

We first construct local solutions.
As in \cite[Proposition~1]{CMT}, we use a fixed point argument in the finite-dimensional Galerkin component;
as the heat equation is quasilinear here, we solve it for given $u_{n, xt}$ by means of \cite[Theorem~V.7.4]{Lady}.
For later use, we allow for general initial data.
\begin{lem}\label{lm:approx:local}
  Let $n \in \N$ and $K \ge 1$.
  Then there is $\tau \in (0, 1)$ with the following property:
  Whenever $\tilde u_0, \tilde v_0 \in V_n$ and $\tilde \theta_0 \in C^{2+\beta_0}([a, b])$ for some $\beta_0 \in (0, 1)$ are such that
  \begin{align}\label{eq:local:data}
    \|\tilde u_0\|_{\lab2} + \|\tilde v_0\|_{\lab2} \le K, \quad
    \frac1K \le \tilde \theta_0 \le K \text{ in } [a, b]
    \quad \text{and} \quad
    \tilde \theta_{0, x} = 0 \text{ on } \{a, b\},
  \end{align}
  there are $\beta \in (0, 1)$, $u \in C^2([0, \tau]; V_n)$ and a positive function $\theta \in C^{2+\beta, 1+\frac\beta2}([a, b] \times [0, \tau])$
  such that \eqref{eq:approx:u} and \eqref{eq:approx:theta} hold in $[0, \tau]$ with $(u_n, \theta_n)$ replaced by $(u, \theta)$,
  and such that $u(\cdot, 0) = \tilde u_0$, $u_t(\cdot, 0) = \tilde v_0$ and $\theta(\cdot, 0) = \tilde \theta_0$.
\end{lem}
\begin{proof}
  We only sketch the main steps (cf.\ also \cite[Proposition~1]{CMT}).
  With $\lambda_i \defs (\frac{i \pi}{b-a})^2$, writing $u = \sum_{i=1}^n \xi_i e_i$ transforms \eqref{eq:approx:u} into the ODE system
  \begin{align}\label{eq:local:ode}
    \xi_{i, tt} + \lambda_i \xi_i = \iab f(\theta) e_{i, x}, \qquad i \in \{1, \dots, n\},
  \end{align}
  with initial data $\xi^0_i \defs \iab \tilde u_0 e_i$ and $\xi^1_i \defs \iab \tilde v_0 e_i$ satisfying $|\xi^0| + |\xi^1| \le K$.
  We fix $\tilde D \in C^2(\R)$ and $\tilde f \in C^1(\R)$ with $\tilde D = D$ and $\tilde f = f$ in $[\frac1{2K}, 2K]$
  such that $\inf_\R \tilde D > 0$, $\tilde D'$ has compact support and $\tilde f$, $\tilde f'$ are bounded,
  and choose $c_1 > 0$ so large and then $\tau \in (0, 1)$ so small (only depending on $n$, $K$, $b-a$, $D$ and $f$) that the set
  \begin{align*}
    X \defs \{\, \xi \in C^2([0, \tau]; \R^n) \mid \xi(0) = \xi^0,\ \xi_t(0) = \xi^1 \text{ and } |\xi_{tt}| \le c_1 \text{ in } [0, \tau] \,\}
  \end{align*}
  has the following properties:
  For $\xi \in X$, the function $b_\xi \defs \sum_{i=1}^n \xi_{i, t} e_{i, x}$ satisfies $|\tilde f(s) b_\xi| \le \frac{1}{2K\tau}$ in $[a, b] \times [0, \tau]$ for all $s \in \R$,
  and solutions of \eqref{eq:local:ode} with initial data $(\xi^0, \xi^1)$ belong to $X$ whenever $|f(\theta)| \le \|\tilde f\|_{L^\infty(\R)}$;
  both are possible as $|\xi^0| + |\xi^1| \le K$.

  For $\xi \in X$, \cite[Theorem~V.7.4]{Lady}
  provides $\beta \in (0, 1)$ and a unique solution $\theta_\xi \in C^{2+\beta, 1+\frac\beta2}([a, b] \times [0, \tau])$ of
  \begin{align*}
    \theta_t = \tilde D(\theta) \theta_{xx} + \tilde D'(\theta) \theta_x^2 - \tilde f(\theta) b_\xi \text{ in } (a, b) \times (0, \tau), \quad
    \theta_x = 0 \text{ on } \{a, b\} \times (0, \tau), \quad
    \theta(\cdot, 0) = \tilde \theta_0,
  \end{align*}
  and the a priori estimates (7.41) and (7.42) in \cite{Lady} together with \cite[Theorem~IV.5.3]{Lady} show that $\beta$ and the norm of $\theta_\xi$ in $C^{2+\beta, 1+\frac\beta2}([a, b] \times [0, \tau])$ are bounded independently of $\xi \in X$.
  By comparison with the spatially homogeneous sub- and supersolutions $\min_{[a, b]} \tilde \theta_0 - \frac{t}{2K\tau}$ and $\max_{[a, b]} \tilde \theta_0 + \frac{t}{2K\tau}$, we have $\frac1{2K} \le \theta_\xi \le 2K$,
  so that $\theta_\xi$ solves \eqref{eq:approx:theta} in $[0, \tau]$ with $u_{n, xt}$ replaced by $b_\xi$.

  Finally, we let $\mc S(\xi) \in X$ denote the solution of \eqref{eq:local:ode} with $\theta$ replaced by $\theta_\xi$ and initial data $(\xi^0, \xi^1)$.
  The uniform Hölder bounds for $\theta_\xi$ and the Arzelà--Ascoli theorem show that $\mc S(X)$ is relatively compact in $C^2([0, \tau]; \R^n)$,
  and together with the uniqueness of $\theta_\xi$, they also imply that $\mc S$ is continuous.
  By Schauder's fixed point theorem, $\mc S$ has a fixed point $\xi \in X$,
  and $u \defs \sum_{i=1}^n \xi_i e_i$ and $\theta \defs \theta_\xi$ have the desired properties, since $u_{xt} = b_\xi$.
\end{proof}

Solutions of the approximate problem depend continuously on the initial data and are, in particular, unique.
We formulate this for a slightly more general class of functions, which also contains the solutions of \eqref{eqf} constructed in Section~\ref{sec:existence} below,
so that a single proof yields continuous dependence and uniqueness both for the approximate and for the original problem.
\begin{lem}\label{lm:unique}
  Let $T \in (0, \infty)$, $K \ge 1$ and let $V = V_n$ for some $n \in \N$ or $V = \habo$.
  Then there is $C > 0$ with the following property:
  Whenever, for $j \in \{1, 2\}$, $u^{(j)}$ and $\theta^{(j)}$ are such that
  \begin{align}\label{eq:unique:reg}
    \begin{cases}
      u^{(j)} \in C^0([0, T]; V) \cap W^{1, \infty}(0, T; \habo) \cap W^{2, \infty}(0, T; \lab2), \\
      \theta^{(j)} \in L^\infty(0, T; \hab) \cap L^2(0, T; H^2(a, b)) \cap C^0([a, b] \times [0, T]), \\
      \theta^{(j)}_t \in L^2(0, T; \lab2) \text{ and } \theta^{(j)} > 0 \text{ in } [a, b] \times [0, T],
    \end{cases}
  \end{align}
  that
  \begin{align}\label{eq:unique:u}
    \iab u^{(j)}_{tt}(\cdot, t) \varphi + \iab u^{(j)}_x(\cdot, t) \varphi_x = \iab f(\theta^{(j)}(\cdot, t)) \varphi_x
    \qquad \text{for all } \varphi \in V \text{ and a.e.\ } t \in (0, T),
  \end{align}
  that $\theta^{(j)}_t = (D(\theta^{(j)}) \theta^{(j)}_x)_x - f(\theta^{(j)}) u^{(j)}_{xt}$ a.e.\ in $(a, b) \times (0, T)$,
  that $\theta^{(j)}_x = 0$ on $\{a, b\}$ for a.e.\ $t \in (0, T)$ and that
  \begin{align}\label{eq:unique:K}
    \begin{cases}
      \frac1K \le \theta^{(j)} \le K                                                    & \text{in } [a, b] \times [0, T], \\
      \|\theta^{(j)}_x(\cdot, t)\|_{\lab2} + \|u^{(j)}_{xt}(\cdot, t)\|_{\lab2} \le K & \text{for a.e.\ } t \in (0, T),
    \end{cases}
  \end{align}
  then
  \begin{align*}
    y \defs \iab (\theta^{(1)} - \theta^{(2)})^2 + \iab (u^{(1)}_t - u^{(2)}_t)^2 + \iab (u^{(1)}_x - u^{(2)}_x)^2
  \end{align*}
  satisfies
  \begin{align}\label{eq:unique:statement}
    y(t) \le C y(0)
    \qquad \text{for all } t \in [0, T].
  \end{align}
  In particular, if $u^{(1)}(\cdot, 0) = u^{(2)}(\cdot, 0)$, $u^{(1)}_t(\cdot, 0) = u^{(2)}_t(\cdot, 0)$ and $\theta^{(1)}(\cdot, 0) = \theta^{(2)}(\cdot, 0)$,
  then $u^{(1)} = u^{(2)}$ and $\theta^{(1)} = \theta^{(2)}$ in $[a, b] \times [0, T]$.
\end{lem}
\begin{proof}
  We let $c_1 > 0$ be a common Lipschitz constant of $D$, $f$ and $f'$ in $[\frac1K, K]$ (recall $D, f \in C^2((0, \infty))$),
  and set $c_2 \defs \min_{[\frac1K, K]} D > 0$ and $c_3 \defs \max_{[\frac1K, K]} (f + |f'|)$.
  The differences $w \defs \theta^{(1)} - \theta^{(2)}$ and $z \defs u^{(1)} - u^{(2)}$ satisfy $z_t(\cdot, t) \in V \subset \habo$ for a.e.\ $t \in (0, T)$.
  As $w \in W^{1, 2}(0, T; \lab2)$, $z \in W^{1, \infty}(0, T; \habo)$ and $z_t \in W^{1, \infty}(0, T; \lab2)$,
  the function $y$ is absolutely continuous, so that it suffices to estimate its derivative a.e.\ in $(0, T)$.
  Moreover, as $w^2(x_1, t) \le w^2(x_2, t) + 2 \iab |w w_x|(\cdot, t)$ for $x_1, x_2 \in [a, b]$, integrating in $x_2$ gives
  \begin{align}\label{eq:unique:gn}
    \|w\|_{\lab\infty}^2 \le \frac{1}{b-a} \|w\|_{\lab2}^2 + 2 \|w\|_{\lab2} \|w_x\|_{\lab2}
    \qquad \text{for a.e.\ } t \in (0, T).
  \end{align}

  \emph{Step 1: The heat equation.}
  Testing the difference of the heat equations with $w$ and integrating by parts, we obtain
  \begin{align*}
          \frac12 \ddt \iab w^2
    &=    - \iab D(\theta^{(1)}) w_x^2
          - \iab \big(D(\theta^{(1)}) - D(\theta^{(2)})\big) \theta^{(2)}_x w_x
          - \iab \big(f(\theta^{(1)}) - f(\theta^{(2)})\big) u^{(1)}_{xt} w \\
    &\pe  + \iab z_t \big( f'(\theta^{(2)}) \theta^{(2)}_x w + f(\theta^{(2)}) w_x \big) \\
    &\le  - c_2 \iab w_x^2
          + K c_1 \|w\|_{\lab\infty} \|w_x\|_{\lab2}
          + K c_1 \|w\|_{\lab\infty} \|w\|_{\lab2} \\
    &\pe  + c_3 \|z_t\|_{\lab2} \big( K \|w\|_{\lab\infty} + \|w_x\|_{\lab2} \big)
  \end{align*}
  for a.e.\ $t \in (0, T)$,
  where in the fourth term we have integrated by parts once more, rewriting $- \iab f(\theta^{(2)}) z_{xt} w = \iab z_t (f(\theta^{(2)}) w)_x$.
  Inserting \eqref{eq:unique:gn} and using Young's inequality, we find $c_4 > 0$ such that
  \begin{align}\label{eq:unique:heat}
    \frac12 \ddt \iab w^2 + \frac{c_2}{2} \iab w_x^2 \le c_4 \left( \iab w^2 + \iab z_t^2 \right)
    \qquad \text{for a.e.\ } t \in (0, T).
  \end{align}

  \emph{Step 2: The wave equation.}
  Testing the difference of the equations in \eqref{eq:unique:u} with $\varphi = z_t(\cdot, t) \in V$ and integrating by parts, we obtain
  \begin{align*}
          \frac12 \ddt \left( \iab z_t^2 + \iab z_x^2 \right)
    &=    \iab \big(f(\theta^{(1)}) - f(\theta^{(2)})\big) z_{xt}
     =    - \iab \Big( f'(\theta^{(1)}) w_x + \big(f'(\theta^{(1)}) - f'(\theta^{(2)})\big) \theta^{(2)}_x \Big) z_t \\
    &\le  \big( c_3 \|w_x\|_{\lab2} + K c_1 \|w\|_{\lab\infty} \big) \|z_t\|_{\lab2}
    \qquad \text{for a.e.\ } t \in (0, T).
  \end{align*}
  By \eqref{eq:unique:gn} and Young's inequality, the right-hand side is bounded by $\frac{c_2}{4} \iab w_x^2 + c_5 (\iab w^2 + \iab z_t^2)$ for some $c_5 > 0$.

  \emph{Step 3: Conclusion.}
  Adding this to \eqref{eq:unique:heat}, we see that $y = \iab w^2 + \iab z_t^2 + \iab z_x^2$ satisfies $\ddt y \le 2 (c_4 + c_5) y$ a.e.\ in $(0, T)$,
  so that \eqref{eq:unique:statement} holds with $C \defs \ure^{2 (c_4 + c_5) T}$.
  Finally, if the initial data coincide, then $y \equiv 0$ in $[0, T]$, which implies the second statement.
\end{proof}

Besides the energy, also the entropy-type functional $- \iab F(\theta_n)$ is controlled, where (as in Section~\ref{sec:intro})
\begin{align}\label{eq:def_F}
  F(s) \defs \int_s^1 \frac{1}{f(\sigma)} \diff\sigma
  \qquad \text{for } s \in (0, \infty).
\end{align}
As $f \in C^1([0, \infty))$ is positive in $(0, \infty)$, $F \in C^2((0, \infty))$ is strictly decreasing.
Moreover, $f \in C^1([0, \infty))$ and $f(0) = 0$ imply $f(s) \le \|f'\|_{C^0([0, 1])} s$ for $s \in [0, 1]$ and hence $F(s) \to \infty$ as $s \searrow 0$,
while the monotonicity of $f$ gives $-F(s) = \int_1^s \frac{1}{f(\sigma)} \diff\sigma \le \frac{s}{f(1)}$ for all $s \in (0, \infty)$.

\begin{lem}\label{lm:approx:energy}
  Let $n \in \N$ and $T \in (0, \infty]$, and let $(u_n, \theta_n)$ be a solution of the approximate problem in $[0, T)$.
  Then it satisfies the energy identity
  \begin{align}\label{eq:approx:energy}
        \frac12 \iab u_{n, t}^2(\cdot, t) + \frac12 \iab u_{n, x}^2(\cdot, t) + \iab \theta_n(\cdot, t)
    =   \frac12 \iab (P_n v_0)^2 + \frac12 \iab (P_n u_0)_x^2 + \iab \theta_{0, n}
  \end{align}
  for all $t \in [0, T)$ (with $\theta_{0, n}$ as in \eqref{eq:approx:theta0}) and hence also the estimate
  \begin{align}\label{eq:approx:energy_bound}
        \frac12 \iab u_{n, t}^2(\cdot, t) + \frac12 \iab u_{n, x}^2(\cdot, t) + \iab \theta_n(\cdot, t)
    \le E_0
    \qquad \text{for all } t \in [0, T)
  \end{align}
  with $E_0$ as in \eqref{eq:def_E0}.
  Moreover, with $F$ as in \eqref{eq:def_F}, it satisfies the entropy identity
  \begin{align}\label{eq:approx:entropy}
    \ddt \iab F(\theta_n) = - \iab \frac{D(\theta_n) f'(\theta_n)}{f^2(\theta_n)} \theta_{n, x}^2
    \qquad \text{in } [0, T)
  \end{align}
  and hence also the estimate
  \begin{align}\label{eq:approx:entropy_bound}
        \int_0^t \iab \frac{D(\theta_n) f'(\theta_n)}{f^2(\theta_n)} \theta_{n, x}^2
    \le (b-a) F(\theta_{\min}) + \frac{E_0}{f(1)}
    \qquad \text{for all } t \in [0, T).
  \end{align}
\end{lem}
\begin{proof}
  Taking $\varphi = u_{n, t}(\cdot, t) \in V_n$ in \eqref{eq:approx:u} gives
  $\frac12 \ddt (\iab u_{n, t}^2 + \iab u_{n, x}^2) = \iab f(\theta_n) u_{n, xt}$ in $[0, T)$,
  while integrating \eqref{eq:approx:theta} over $(a, b)$ gives $\ddt \iab \theta_n = - \iab f(\theta_n) u_{n, xt}$ in $[0, T)$.
  Adding these identities, integrating in time and using \eqref{eq:approx:data}, we obtain \eqref{eq:approx:energy}.
  Then \eqref{eq:approx:energy_bound} follows from \eqref{eq:approx:Pn} and \eqref{eq:approx:theta0_props}.

  Next, as $F' = -\frac1f$, \eqref{eq:approx:theta}, an integration by parts and $\iab u_{n, xt} = 0$ yield
  \begin{align*}
        \ddt \iab F(\theta_n)
    =   - \iab \frac{\big(D(\theta_n) \theta_{n, x}\big)_x}{f(\theta_n)} + \iab u_{n, xt}
    =   - \iab \frac{D(\theta_n) f'(\theta_n)}{f^2(\theta_n)} \theta_{n, x}^2
    \qquad \text{in } [0, T),
  \end{align*}
  that is, \eqref{eq:approx:entropy}.
  Integrating in time and using that $F$ is decreasing, $\theta_{0, n} \ge \theta_{\min}$, $-F(s) \le \frac{s}{f(1)}$ for $s > 0$ and \eqref{eq:approx:energy_bound}, we obtain
  \begin{align*}
          \int_0^t \iab \frac{D(\theta_n) f'(\theta_n)}{f^2(\theta_n)} \theta_{n, x}^2
    &=    \iab F(\theta_{0, n}) - \iab F(\theta_n(\cdot, t)) \\
    &\le  (b-a) F(\theta_{\min}) + \frac{1}{f(1)} \iab \theta_n(\cdot, t)
     \le  (b-a) F(\theta_{\min}) + \frac{E_0}{f(1)}
  \end{align*}
  for all $t \in [0, T)$, that is, \eqref{eq:approx:entropy_bound}.
\end{proof}

\begin{prop}\label{prop:approx}
  For all $n \in \N$, there exists a unique global solution $(u_n, \theta_n)$ of the approximate problem in the sense of Definition~\ref{def:approx}.
\end{prop}
\begin{proof}
  \emph{Step 1: Bounds in bounded time intervals.}
  Let $T \in (0, \infty)$ and let $(u_n, \theta_n)$ be a solution of the approximate problem in $[0, T)$.
  By \eqref{eq:approx:energy_bound} and the Poincaré inequality, there is $c_1 > 0$ independent of $T$ such that
  $\|u_{n, t}(\cdot, t)\|_{\lab2} + \|u_n(\cdot, t)\|_{\lab2} \le c_1$ and $\|\theta_n(\cdot, t)\|_{\lab1} \le c_1$ for all $t \in [0, T)$.
  In view of \remitemref{rem:approx}{rem:approx:ii} and \eqref{eq:approx:theta0_props}, Lemma~\ref{lm:moser} (applied with $K_v = K_\varphi = c_1$ and $K_0 = \theta_{\max}$) thus yields $c_2 \ge \theta_{\max}$ independent of $T$ such that $\theta_n \le c_2$ in $[a, b] \times [0, T)$.
  Moreover, as all norms on the finite-dimensional space $V_n$ are equivalent, there is $c_3 > 0$ independent of $T$ such that $|u_{n, xt}| \le c_3$ in $[a, b] \times [0, T)$.
  Since $f(s) \le c_4 s$ for $s \in [0, c_2]$ with $c_4 \defs \|f'\|_{C^0([0, c_2])}$,
  the spatially homogeneous function $\underline \theta(t) \defs \theta_{\min} \cdot \ure^{-c_3 c_4 t}$ is a subsolution of \eqref{eq:approx:theta},
  so that the comparison principle and \eqref{eq:approx:theta0_props} imply $\theta_n \ge \underline \theta(T) > 0$ in $[a, b] \times [0, T)$.
  Consequently, for all $t_0 \in [0, T)$, the data $(\tilde u_0, \tilde v_0, \tilde \theta_0) \defs (u_n(\cdot, t_0), u_{n, t}(\cdot, t_0), \theta_n(\cdot, t_0))$ fulfil the assumptions of Lemma~\ref{lm:approx:local}, in particular \eqref{eq:local:data}, with
  \begin{align*}
    K = K(T) \defs \max\left\{1, c_1, c_2, \frac{\ure^{c_3 c_4 T}}{\theta_{\min}}\right\}.
  \end{align*}
  Here, we note that $\theta_n(\cdot, t_0) \in C^{2+\beta}([a, b])$ for some $\beta \in (0, 1)$ by Definition~\ref{def:approx} and that $\theta_{n, x}(\cdot, t_0) = 0$ on $\{a, b\}$ by \eqref{eq:approx:theta}.

  \emph{Step 2: Uniqueness.}
  Let $(u_n, \theta_n)$ and $(\tilde u_n, \tilde \theta_n)$ be solutions of the approximate problem in $[0, T)$ and $[0, \tilde T)$, respectively, and let $T' \in (0, \min\{T, \tilde T\})$.
  By \eqref{eq:approx:reg}, the functions $u_n$, $\tilde u_n$, $\theta_n$, $\tilde \theta_n$ and their derivatives appearing there are continuous in $[a, b] \times [0, T']$,
  and $\theta_n$ and $\tilde \theta_n$ are positive.
  Hence, Lemma~\ref{lm:unique} (with $V = V_n$, $T'$ in place of $T$ and some $K \ge 1$) implies that both solutions coincide in $[a, b] \times [0, T']$.
  As $T'$ was arbitrary, they coincide in $[a, b] \times [0, \min\{T, \tilde T\})$.

  \emph{Step 3: Global existence.}
  Let $S$ denote the set of all $T \in (0, \infty]$ for which there is a solution of the approximate problem in $[0, T)$, and set $T_{\max, n} \defs \sup S$.
  As $\theta_{0, n} \in C^\infty([a, b])$ satisfies $\theta_{0, n, x} = 0$ on $\{a, b\}$ and \eqref{eq:approx:theta0_props},
  Lemma~\ref{lm:approx:local} (with $\tilde u_0 = P_n u_0$, $\tilde v_0 = P_n v_0$ and $\tilde \theta_0 = \theta_{0, n}$) shows that $S$ is nonempty, that is, $T_{\max, n} > 0$.
  By Step~2, solutions in $[0, T)$ for different $T \in S$ coincide on their common domain,
  so that they define a solution $(u_n, \theta_n)$ of the approximate problem in $[0, T_{\max, n})$.
  Suppose that $T_{\max, n} < \infty$.
  Let $\tau \in (0, 1)$ be as given by Lemma~\ref{lm:approx:local} for $K \defs K(T_{\max, n})$ and set $t_0 \defs \max\{0, T_{\max, n} - \frac\tau2\}$.
  By Step~1, we may extend $(u_n, \theta_n)$ beyond $t_0$ by the (time-shifted) local solution provided by Lemma~\ref{lm:approx:local} in $[t_0, t_0 + \tau]$ for the data at $t_0$.
  As \eqref{eq:approx:u} and \eqref{eq:approx:theta} hold up to $t_0$ on both sides, $u_{n, tt}$ and $\theta_{n, t}$ are continuous at $t_0$,
  so that we obtain a solution of the approximate problem in $[0, t_0 + \tau)$.
  As $t_0 + \tau > T_{\max, n}$, this contradicts the definition of $T_{\max, n}$.
  Therefore, $T_{\max, n} = \infty$, and uniqueness follows from Step~2.
\end{proof}

\section{Uniform bounds for the temperature}\label{sec:bounds}
In this section, we show that the temperature components of the approximate solutions are bounded from above and below by positive constants,
uniformly in $n \in \N$ and in time.
Both bounds rely on Lemma~\ref{lm:moser}, which only requires bounds for $u_{n, t}$ in $L^\infty(0, \infty; \lab2)$ and for $\theta_n$ in $L^\infty(0, \infty; \lab1)$;
these are provided by the energy estimate \eqref{eq:approx:energy_bound}.
For the upper bound, we apply it to $\theta_n$ itself.
For the lower bound, we apply it to $F(\theta_n) - F(M)$, where $F$ is the entropy-type function in \eqref{eq:def_F} and $M$ is the upper bound for $\theta_n$:
This function is a subsolution of a parabolic equation of the form \eqref{eq:moser:eq} (with $\chi \equiv 1$ and a diffusion coefficient bounded from below by a positive constant),
and its $L^1$ norm is controlled by the entropy identity \eqref{eq:approx:entropy}.
As $F(s) \to \infty$ for $s \searrow 0$, an upper bound for $F(\theta_n)$ then translates into a positive lower bound for $\theta_n$.

\begin{lem}\label{lm:upper}
  Let $(u_n, \theta_n)$, $n \in \N$, be the global solutions of the approximate problem given by Proposition~\ref{prop:approx}.
  Then there is $C > 0$ such that $\theta_n \le C$ in $[a, b] \times [0, \infty)$ for all $n \in \N$.
\end{lem}
\begin{proof}
  By \eqref{eq:approx:energy_bound} and \eqref{eq:approx:theta0_props}, \eqref{eq:moser:K} holds for $v = u_{n, t}$, $\varphi = \theta_n$ and $T = \infty$
  with $K_v \defs \sqrt{2 E_0}$, $K_\varphi \defs E_0$ and $K_0 \defs \theta_{\max}$ for all $n \in \N$.
  In view of \remitemref{rem:approx}{rem:approx:ii}, the lemma therefore follows from Lemma~\ref{lm:moser} (applied with these constants, $k_{D_\varphi} = k_D$ and $K_\chi = \kf \max\{1, \frac1\alpha\}$)
  to $(\varphi, v, D_\varphi, \chi) \defs (\theta_n, u_{n, t}, D(\theta_n), f)$ and $T = \infty$.
\end{proof}

\begin{lem}\label{lm:lower}
  Let $(u_n, \theta_n)$, $n \in \N$, be the global solutions of the approximate problem given by Proposition~\ref{prop:approx}.
  Then there is $c > 0$ such that $\theta_n \ge c$ in $[a, b] \times [0, \infty)$ for all $n \in \N$.
\end{lem}
\begin{proof}
  By Lemma~\ref{lm:upper}, there is $M > 0$ such that $\theta_n \le M$ in $[a, b] \times [0, \infty)$ for all $n \in \N$.
  For $n \in \N$, we set $z_n \defs F(\theta_n) - F(M) = \int_{\theta_n}^M \frac{1}{f(\sigma)} \diff\sigma \ge 0$ with $F$ as in \eqref{eq:def_F}.
  Since $\theta_{n, x} = -f(\theta_n) z_{n, x}$, \eqref{eq:approx:theta} implies
  \begin{align}\label{eq:lowbound:z}
          z_{n, t}
    &=    - \frac{\theta_{n, t}}{f(\theta_n)}
     =    - \frac{\big(D(\theta_n) \theta_{n, x}\big)_x}{f(\theta_n)} + u_{n, xt}
     =    \frac{\big(D(\theta_n) f(\theta_n) z_{n, x}\big)_x}{f(\theta_n)} + u_{n, xt} \notag \\
    &=    \big(D(\theta_n) z_{n, x}\big)_x - D(\theta_n) f'(\theta_n) z_{n, x}^2 + u_{n, xt}
    \qquad \text{in } (a, b) \times (0, \infty),
  \end{align}
  and $z_{n, x} = 0$ on $\{a, b\} \times (0, \infty)$.
  As $f' \ge 0$, \eqref{eq:lowbound:z} entails $z_{n, t} \le (D(\theta_n) z_{n, x})_x + u_{n, xt}$.
  Since $1 \le \theta_n + 1 \le M + 1$, \eqref{conD} gives $D(\theta_n) \ge k_D \min\{1, (M+1)^{m-1}\}$,
  and as $F \in C^2((0, \infty))$, \remitemref{rem:approx}{rem:approx:iii} shows $z_n \in C^{2, 1}([a, b] \times [0, \infty))$.
  Therefore, \eqref{eq:moser:reg}--\eqref{eq:moser:Ag} hold for $(\varphi, v, D_\varphi, \chi) \defs (z_n, -u_{n, t}, D(\theta_n), 1)$,
  $k_{D_\varphi} \defs k_D \min\{1, (M+1)^{m-1}\}$ and $K_\chi \defs 1$, with $m$ and $\alpha$ both replaced by $1$.

  By the entropy identity \eqref{eq:approx:entropy}, $t \mapsto \iab z_n(\cdot, t)$ is nonincreasing.
  Since $\theta_n(\cdot, 0) = \theta_{0, n} \ge \theta_{\min} > 0$ by \eqref{eq:approx:theta0_props} and $F$ is decreasing,
  this implies $\iab z_n \le (b-a) (F(\theta_{\min}) - F(M))$ in $(0, \infty)$ as well as $z_n(\cdot, 0) \le F(\theta_{\min}) - F(M)$.
  Together with \eqref{eq:approx:energy_bound}, this shows that \eqref{eq:moser:K} holds for $v = -u_{n, t}$, $\varphi = z_n$ and $T = \infty$
  with $K_v \defs \sqrt{2 E_0}$, $K_\varphi \defs (b-a) (F(\theta_{\min}) - F(M))$ and $K_0 \defs F(\theta_{\min}) - F(M)$ for all $n \in \N$.
  Therefore, Lemma~\ref{lm:moser} (with $T = \infty$) yields $c_1 > 0$ such that $z_n \le c_1$ in $(a, b) \times (0, \infty)$ for all $n \in \N$.
  Finally, as $F(s) \to \infty$ for $s \searrow 0$, we can choose $c \in (0, M)$ with $F(c) - F(M) > c_1$,
  so that $F(\theta_n) - F(M) = z_n \le c_1 < F(c) - F(M)$ and the monotonicity of $F$ imply $\theta_n > c$ in $(a, b) \times (0, \infty)$ and hence, by continuity, $\theta_n \ge c$ in $[a, b] \times [0, \infty)$ for all $n \in \N$.
\end{proof}

\section{A priori estimates for higher derivatives}\label{sec:apriori}
Throughout this section, $(u_n, \theta_n)$, $n \in \N$, denote the global solutions of the approximate problem given by Proposition~\ref{prop:approx}.
By Lemma~\ref{lm:upper} and Lemma~\ref{lm:lower}, there exist $k_\theta, K_\theta > 0$ such that for all $n \in \N$,
\begin{align}\label{eq:apriori:theta}
  k_\theta \le \theta_n \le K_\theta
  \qquad \text{in } [a, b] \times [0, \infty).
\end{align}
We set
\begin{align}\label{eq:def_psi}
  \Sigma(s) \defs \int_1^s \frac{D(\sigma)}{\sqrt \sigma} \diff\sigma
  \text{ for } s \in (0, \infty), \quad
  \psi_n \defs \Sigma(\theta_n)
  \quad \text{and} \quad
  \ol{\psi_n}(t) \defs \frac{1}{b-a} \iab \psi_n(\cdot, t),
\end{align}
that is, $\ol{\psi_n}$ is the spatial mean of $\psi_n$.
As $D \in C^2((0, \infty))$ is positive, $\Sigma \in C^3((0, \infty))$ is strictly increasing,
so that $\Sigma^{-1} \in C^3(\Sigma((0, \infty)))$, where $\Sigma((0, \infty))$ is an open interval.
We set
\begin{align}\label{eq:def_gh}
  g(s) \defs \Sigma'(\Sigma^{-1}(s)) f(\Sigma^{-1}(s))
  \quad \text{and} \quad
  h(s) \defs f(\Sigma^{-1}(s))
  \qquad \text{for $s \in \Sigma((0, \infty))$}.
\end{align}
Since $\Sigma' \in C^2((0, \infty))$ and $f \in C^2((0, \infty))$, we have $g, h \in C^2(\Sigma((0, \infty)))$.
Moreover, $g = \Sigma' f > 0$ and $h' = \frac{f'}{\Sigma'} > 0$ (both evaluated at $\Sigma^{-1}(s)$) in $\Sigma((0, \infty))$, since $f$ and $f'$ are positive in $(0, \infty)$.
By \eqref{eq:apriori:theta}, both $\psi_n$ and $\ol{\psi_n}$ take values in the compact interval $\Sigma([k_\theta, K_\theta]) \subset \Sigma((0, \infty))$.
Furthermore, $\psi_n \in C^{2, 1}([a, b] \times [0, \infty))$ with
\begin{align}\label{eq:apriori:psi_x}
  \psi_{n, x} = \Sigma'(\theta_n) \theta_{n, x} = \frac{D(\theta_n)}{\sqrt{\theta_n}} \theta_{n, x}
  \qquad \text{in } [a, b] \times [0, \infty).
\end{align}
Finally, we will frequently use that
\begin{align}\label{eq:func:sob_poinc}
  \|\varphi - \ol \varphi\|_{\lab\infty} \le \sqrt{b-a} \|\varphi_x\|_{\lab2}
  \qquad \text{for all } \varphi \in C^1([a, b]), \text{ where } \ol \varphi \defs \frac{1}{b-a} \iab \varphi,
\end{align}
which follows from the existence of $x_0 \in [a, b]$ with $\varphi(x_0) = \ol \varphi$ and $|\varphi(x) - \varphi(x_0)| \le \iab |\varphi_x|$ for $x \in [a, b]$.
Consequently, if $G \in C^1(\Sigma([k_\theta, K_\theta]))$ and $\varphi \in C^1([a, b])$ takes values in $\Sigma([k_\theta, K_\theta])$, then so does $\ol \varphi$, and the mean value theorem implies
\begin{align}\label{eq:func:mvt}
  \iab |G(\varphi) - G(\ol \varphi)| |w| \le \max_{\Sigma([k_\theta, K_\theta])} |G'| \cdot \sqrt{b-a} \|\varphi_x\|_{\lab2} \|w\|_{\lab1}
  \qquad \text{for all } w \in \lab1.
\end{align}
Moreover, if $\varphi \in C^2([a, b])$ satisfies $\varphi_x = 0$ on $\{a, b\}$, then an integration by parts, Hölder's inequality and \eqref{eq:func:sob_poinc} give
$\iab \varphi_x^4 = - 3 \iab \varphi_x^2 \varphi_{xx} (\varphi - \ol \varphi) \le 3 \sqrt{b-a} \|\varphi_x\|_{\lab2} \|\varphi_x\|_{\lab4}^2 \|\varphi_{xx}\|_{\lab2}$, that is,
\begin{align}\label{eq:apriori:gn}
  \|\varphi_x\|_{\lab4}^2 \le 3 \sqrt{b-a} \|\varphi_x\|_{\lab2} \|\varphi_{xx}\|_{\lab2}
\end{align}
(cf.\ also the Gagliardo--Nirenberg inequality in the form of \cite[Lemma~A.3]{FuestGlobalSolutionsHomogeneous2020}).

\begin{lem}\label{lm:func}
  Let $(u_n, \theta_n)$, $n \in \N$, be as in Proposition~\ref{prop:approx} and let $0 < k_A \le K_A$.
  Then there exist $c, C > 0$ such that for all $n \in \N$, all $t \in [0, \infty)$ and all $A \in [k_A, K_A]$,
  \begin{align}\label{eq:func:statement}
    &\pe \frac{A}{2} \ddt \iab \psi_{n, x}^2 + \frac12 \ddt \left( \iab u_{n, xt}^2 + \iab u_{n, xx}^2 \right) + c \iab \psi_{n, xx}^2 \notag \\
    &\le  C \left( \iab \psi_{n, x}^2 \right) \left( \iab u_{n, xt}^2 \right) + \big( A g(\ol{\psi_n}) - h'(\ol{\psi_n})\big) \iab \psi_{n, xx} u_{n, xt},
  \end{align}
  where all terms are evaluated at time $t$ and $\psi_n$, $\ol{\psi_n}$, $g$ and $h$ are as in \eqref{eq:def_psi} and \eqref{eq:def_gh}.
\end{lem}
\begin{proof}
  With $k_\theta$ and $K_\theta$ as in \eqref{eq:apriori:theta}, we set $c_1 \defs \min_{[k_\theta, K_\theta]} D > 0$ and $c_2 \defs \max_{\Sigma([k_\theta, K_\theta])} (|g'| + |h''|)$.
  Moreover, we fix $n \in \N$ and $t \in [0, \infty)$; below, all functions are evaluated at time $t$.

  \emph{Step 1: The temperature part.}
  As $\psi_{n, x} = 0$ on $\{a, b\} \times [0, \infty)$ by \eqref{eq:apriori:psi_x} and \eqref{eq:approx:theta},
  \remitemref{rem:approx}{rem:approx:iii} asserts that $\iab \psi_{n, x}^2$ is continuously differentiable with $\frac12 \ddt \iab \psi_{n, x}^2 = - \iab \psi_{n, xx} \psi_{n, t}$.
  Thus, \eqref{eq:approx:theta} implies
  \begin{align}\label{eq:func:first_psi}
        \frac12 \ddt \iab \psi_{n, x}^2
    &=  - \iab \psi_{n, xx} \Sigma'(\theta_n) \theta_{n, t} \notag \\
    &=  - \iab \psi_{n, xx} \Sigma'(\theta_n) \big(D(\theta_n) \theta_{n, x}\big)_x
        + \iab \psi_{n, xx} \Sigma'(\theta_n) f(\theta_n) u_{n, xt}
     \sfed I_1 + I_2.
  \end{align}
  As $D(\theta_n) \theta_{n, x} = \sqrt{\theta_n} \psi_{n, x}$ by \eqref{eq:apriori:psi_x}, we have
  \begin{align*}
      \Sigma'(\theta_n) \big(D(\theta_n) \theta_{n, x}\big)_x
    = \frac{D(\theta_n)}{\sqrt{\theta_n}} \big(\sqrt{\theta_n} \psi_{n, x}\big)_x
    = D(\theta_n) \psi_{n, xx} + \frac{D(\theta_n) \theta_{n, x} \psi_{n, x}}{2 \theta_n}
    = D(\theta_n) \psi_{n, xx} + \frac{\psi_{n, x}^2}{2 \sqrt{\theta_n}}.
  \end{align*}
  Moreover, an integration by parts and $\theta_{n, x} = \frac{\sqrt{\theta_n} \psi_{n, x}}{D(\theta_n)}$ give
  \begin{align*}
      \iab \frac{\psi_{n, x}^2 \psi_{n, xx}}{\sqrt{\theta_n}}
    = \frac13 \iab \frac{(\psi_{n, x}^3)_x}{\sqrt{\theta_n}}
    = \frac16 \iab \frac{\psi_{n, x}^3 \theta_{n, x}}{\theta_n^{\frac32}}
    = \frac16 \iab \frac{\psi_{n, x}^4}{\theta_n D(\theta_n)},
  \end{align*}
  so that \eqref{eq:apriori:theta} and the definition of $c_1$ (as the minimum of $D$ on $[k_\theta, K_\theta]$) imply
  \begin{align}\label{eq:func:I1}
          I_1
    &=    - \iab D(\theta_n) \psi_{n, xx}^2 - \frac{1}{12} \iab \frac{\psi_{n, x}^4}{\theta_n D(\theta_n)}
     \le  - c_1 \iab \psi_{n, xx}^2
  \end{align}
  (cf.\ also the calculations in \cite[Theorems~2.1 and 3.1]{CieslakEtAlNonlinearFisherInformation2025}).

  Since $\Sigma'(\theta_n) f(\theta_n) = g(\psi_n)$ by \eqref{eq:def_gh}, we further have
  \begin{align}\label{eq:func:I2}
          I_2
     =    \iab \big(g(\psi_n) - g(\ol{\psi_n})\big) \psi_{n, xx} u_{n, xt}
     +    g(\ol{\psi_n}) \iab \psi_{n, xx} u_{n, xt}
     \sfed I_{2, 1} + I_{2, 2}.
  \end{align}
  Using \eqref{eq:func:mvt} with $\varphi = \psi_n$ and $G = g$, the bound $|g'| \le c_2$ on $\Sigma([k_\theta, K_\theta])$,
  and Hölder's inequality, we obtain
  \begin{align}\label{eq:func:I21}
          I_{2, 1}
    &\le  c_2 \sqrt{b-a} \|\psi_{n, x}\|_{\lab2} \|\psi_{n, xx} u_{n, xt}\|_{\lab1} \notag \\
    &\le  c_2 \sqrt{b-a} \|\psi_{n, x}\|_{\lab2} \|\psi_{n, xx}\|_{\lab2} \|u_{n, xt}\|_{\lab2}.
  \end{align}

  \emph{Step 2: The displacement part.}
  As $u_{n, xxt} \in V_n$ by \remitemref{rem:approx}{rem:approx:i}, we may take $\varphi = -u_{n, xxt}$ in \eqref{eq:approx:u}.
  Integrations by parts and $f(\theta_n) = h(\psi_n)$ (cf.\ \eqref{eq:def_gh}) yield
  \begin{align}\label{eq:func_first_u}
    &\pe  \frac12 \ddt \left( \iab u_{n, xt}^2 + \iab u_{n, xx}^2 \right)
     =    \iab \big(f(\theta_n)\big)_x u_{n, xxt}
     =    - \iab \big(h(\psi_n)\big)_{xx} u_{n, xt} \notag \\
    &=    - \iab h''(\psi_n) \psi_{n, x}^2 u_{n, xt}
          - \iab \big(h'(\psi_n) - h'(\ol{\psi_n})\big) \psi_{n, xx} u_{n, xt}
          - h'(\ol{\psi_n}) \iab \psi_{n, xx} u_{n, xt} \notag \\
    &\sfed  J_1 + J_2 + J_3.
  \end{align}
  Hence, by $|h''(\psi_n)| \le c_2$, Hölder's inequality and \eqref{eq:apriori:gn},
  \begin{align}\label{eq:func:J1}
          J_1
    &\le  c_2 \|\psi_{n, x}\|_{\lab4}^2 \|u_{n, xt}\|_{\lab2}
     \le  3 c_2 \sqrt{b-a} \|\psi_{n, x}\|_{\lab2} \|\psi_{n, xx}\|_{\lab2} \|u_{n, xt}\|_{\lab2},
  \end{align}
  and, analogously, \eqref{eq:func:mvt} with $G = h'$ (now using $|h''| \le c_2$ in $\Sigma([k_\theta, K_\theta])$) and Hölder's inequality yield
  \begin{align}\label{eq:func:J2}
          J_2
    &\le  c_2 \sqrt{b-a} \|\psi_{n, x}\|_{\lab2} \|\psi_{n, xx}\|_{\lab2} \|u_{n, xt}\|_{\lab2}.
  \end{align}

  \emph{Step 3: Conclusion.}
  Multiplying \eqref{eq:func:first_psi} by $A \in [k_A, K_A]$, adding \eqref{eq:func_first_u}, inserting \eqref{eq:func:I1}, \eqref{eq:func:I2}, \eqref{eq:func:I21}, \eqref{eq:func:J1} and \eqref{eq:func:J2}
  and using Young's inequality, we obtain
  \begin{align*}
    &\pe  \frac{A}{2} \ddt \iab \psi_{n, x}^2 + \frac12 \ddt \left( \iab u_{n, xt}^2 + \iab u_{n, xx}^2 \right) \\
    &=    A I_1 + (A I_{2, 1} + J_1 + J_2) + (A I_{2, 2} + J_3) \\
    &\le  - c_1 k_A \iab \psi_{n, xx}^2
          + (K_A + 4) c_2 \sqrt{b-a} \|\psi_{n, x}\|_{\lab2} \|\psi_{n, xx}\|_{\lab2} \|u_{n, xt}\|_{\lab2} \\
    &\pe  + \big( A g(\ol{\psi_n}) - h'(\ol{\psi_n})\big) \iab \psi_{n, xx} u_{n, xt} \\
    &\le  - \frac{c_1 k_A}{2} \iab \psi_{n, xx}^2
          + \frac{(K_A + 4)^2 c_2^2 (b-a)}{2 c_1 k_A} \left( \iab \psi_{n, x}^2 \right) \left( \iab u_{n, xt}^2 \right) \\
    &\pe  + \big( A g(\ol{\psi_n}) - h'(\ol{\psi_n})\big) \iab \psi_{n, xx} u_{n, xt},
  \end{align*}
  which is \eqref{eq:func:statement} with $c \defs \frac{c_1 k_A}{2}$ and $C \defs \frac{(K_A + 4)^2 c_2^2 (b-a)}{2 c_1 k_A}$.
\end{proof}

Lemma~\ref{lm:func} shows how $A$ should be chosen.
For $D \equiv 1$ and $f(s) = s$, we have $g = h'$, so that the last term in \eqref{eq:func:statement} vanishes for $A \equiv 1$ (cf.\ \cite{BC1}, \cite{BC2});
for $D \equiv 1$ and $f(s) = s^\alpha$ with $\alpha \in [1, \frac32)$, it vanishes for $A \equiv \alpha$.
In general, no constant $A$ has this property.
However, the critical coefficients in Lemma~\ref{lm:func} are only evaluated at the spatial mean $\ol{\psi_n}$:
The differences $g(\psi_n) - g(\ol{\psi_n})$ and $h'(\psi_n) - h'(\ol{\psi_n})$ have been absorbed by the dissipative term by means of \eqref{eq:func:mvt},
and the remaining values at $\ol{\psi_n}$ do not depend on $x$ and have thus been taken out of the integrals.
Therefore, it suffices to choose $A$ depending on time only, namely $A = \widetilde A(\ol{\psi_n}(t))$ with
\begin{align}\label{eq:def_tilde_A}
  \widetilde A(s) \defs \frac{h'(s)}{g(s)} = \frac{\sigma f'(\sigma)}{D^2(\sigma) f(\sigma)} \bigg|_{\sigma = \Sigma^{-1}(s)}
  \qquad \text{for } s \in \Sigma((0, \infty)).
\end{align}
The additional term involving the time derivative of $A$ can then be controlled by means of the entropy.
(Adding and subtracting values at a spatially constant state in order to apply the Poincaré inequality
has also been used in \cite{FuestGlobalSolutionsHomogeneous2020} near homogeneous steady states; there, however, this state is fixed.)
\begin{lem}\label{lm:apes}
  Let $(u_n, \theta_n)$, $n \in \N$, be as in Proposition~\ref{prop:approx}.
  Then there is $C > 0$ such that
  \begin{align}\label{eq:apes:statement}
    \iab \theta_{n, x}^2(\cdot, t) + \iab u_{n, xt}^2(\cdot, t) + \iab u_{n, xx}^2(\cdot, t) \le C
    \qquad \text{for all $t \in [0, \infty)$ and all $n \in \N$}
  \end{align}
  and
  \begin{align}\label{eq:apes:dissipation}
    \int_0^\infty \iab \theta_{n, xx}^2 \le C
    \qquad \text{for all $n \in \N$}.
  \end{align}
\end{lem}
\begin{proof}
  Since $h' \in C^1(\Sigma((0, \infty)))$ and $g \in C^1(\Sigma((0, \infty)))$ is positive,
  the function $\widetilde A$ defined in \eqref{eq:def_tilde_A} belongs to $C^1(\Sigma((0, \infty)))$ and is positive.
  With $k_\theta$ and $K_\theta$ as in \eqref{eq:apriori:theta}, we set $k_A \defs \min_{\Sigma([k_\theta, K_\theta])} \widetilde A > 0$ and $K_A \defs \max_{\Sigma([k_\theta, K_\theta])} \widetilde A$,
  and let $c_1, c_2 > 0$ denote the constants $c$ and $C$ given by Lemma~\ref{lm:func} for these $k_A$ and $K_A$.
  For $n \in \N$, we define
  \begin{align*}
    A_n(t) \defs \widetilde A(\ol{\psi_n}(t)), \quad
    y_{n, 1}(t) \defs \iab \psi_{n, x}^2(\cdot, t)
    \quad \text{and} \quad
    y_{n, 2}(t) \defs 1 + \iab u_{n, xt}^2(\cdot, t) + \iab u_{n, xx}^2(\cdot, t)
  \end{align*}
  for $t \in [0, \infty)$, with $\psi_n$ and $\ol{\psi_n}$ as in \eqref{eq:def_psi}.
  By \remitemref{rem:approx}{rem:approx:iii}, $y_{n, 1}, y_{n, 2} \in C^1([0, \infty))$.
  Moreover, as $\psi_{n, t}$ is continuous in $[a, b] \times [0, \infty)$, $A_n \in C^1([0, \infty))$, and $k_A \le A_n \le K_A$ since $\ol{\psi_n}$ takes values in $\Sigma([k_\theta, K_\theta])$.
  Applying Lemma~\ref{lm:func} with $A = A_n(t)$ for each $t \in [0, \infty)$, we obtain
  \begin{align}\label{eq:apes:func}
    A_n \ddt y_{n, 1} + \ddt y_{n, 2} + 2 c_1 \iab \psi_{n, xx}^2 \le 2 c_2 y_{n, 1} y_{n, 2}
    \qquad \text{in } [0, \infty).
  \end{align}

  \emph{Step 1: The derivative of $A_n$.}
  We recall that $\Sigma'(\theta_n) f(\theta_n) = g(\psi_n)$ by \eqref{eq:def_gh}.
  Thus, \eqref{eq:approx:theta}, an integration by parts and $\iab u_{n, xt} = 0$ give
  \begin{align*}
          (b-a) \ddt \ol{\psi_n}
    &=    \iab \Sigma'(\theta_n) \theta_{n, t}
     =    \iab \Sigma'(\theta_n) \big(D(\theta_n) \theta_{n, x}\big)_x
          - \iab g(\psi_n) u_{n, xt} \\
    &=    - \iab \Sigma''(\theta_n) D(\theta_n) \theta_{n, x}^2
          - \iab \big(g(\psi_n) - g(\ol{\psi_n})\big) u_{n, xt}
    \qquad \text{in } [0, \infty).
  \end{align*}
  Here, $D(\theta_n) \theta_{n, x}^2 = \frac{\theta_n}{D(\theta_n)} \psi_{n, x}^2$ by \eqref{eq:apriori:psi_x},
  and we may apply \eqref{eq:func:mvt} with $\varphi = \psi_n$ and $G = g$.
  Together with \eqref{eq:apriori:theta}, Hölder's inequality and Young's inequality, we obtain
  \begin{align*}
          \Big| \ddt \ol{\psi_n} \Big|
    &\le  \frac{c_3}{b-a} \iab \psi_{n, x}^2
          + \frac{c_4}{\sqrt{b-a}} \|\psi_{n, x}\|_{\lab2} \|u_{n, xt}\|_{\lab1}
     \le  \frac{c_3}{b-a} y_{n, 1}
          + c_4 \|\psi_{n, x}\|_{\lab2} \|u_{n, xt}\|_{\lab2} \\
    &\le  c_5 (y_{n, 1} + y_{n, 2})
    \qquad \text{in } [0, \infty) \text{ for all } n \in \N,
  \end{align*}
  where $c_3 \defs \max_{\sigma \in [k_\theta, K_\theta]} \frac{\sigma |\Sigma''(\sigma)|}{D(\sigma)}$, $c_4 \defs \max_{\Sigma([k_\theta, K_\theta])} |g'|$ and $c_5 \defs \frac{c_3}{b-a} + \frac{c_4}{2}$.
  Therefore, $|\ddt A_n| \le c_6 (y_{n, 1} + y_{n, 2})$ with $c_6 \defs c_5 \max_{\Sigma([k_\theta, K_\theta])} |\widetilde A'|$,
  and \eqref{eq:apes:func} and $A_n \ge k_A$ imply
  \begin{align}\label{eq:apes:ode}
    &\pe  \ddt \big( A_n y_{n, 1} + y_{n, 2}\big) + 2 c_1 \iab \psi_{n, xx}^2 \notag \\
    &=    \Big(\ddt A_n\Big) y_{n, 1} + A_n \ddt y_{n, 1} + \ddt y_{n, 2} + 2 c_1 \iab \psi_{n, xx}^2 \notag \\
    &\le  c_6 y_{n, 1} (y_{n, 1} + y_{n, 2}) + 2 c_2 y_{n, 1} y_{n, 2}
     \le  c_7 y_{n, 1} \big( A_n y_{n, 1} + y_{n, 2} \big)
  \end{align}
  in $[0, \infty)$, where $c_7 \defs \frac{c_6 + 2c_2}{\min\{1, k_A\}}$.
  Dropping the nonnegative term $2 c_1 \iab \psi_{n, xx}^2$ and integrating yields
  \begin{align}\label{eq:apes:gronwall}
    A_n(t) y_{n, 1}(t) + y_{n, 2}(t) \le \big( K_A y_{n, 1}(0) + y_{n, 2}(0) \big) \exp\left(c_7 \int_0^t y_{n, 1}(s) \ds \right)
  \end{align}
  for all $t \in [0, \infty)$ and all $n \in \N$.

  \emph{Step 2: Initial data.}
  By \eqref{eq:approx:data}, \eqref{eq:apriori:psi_x}, \eqref{eq:apriori:theta} and \eqref{eq:approx:theta0_props},
  \begin{align*}
        y_{n, 1}(0)
    =   \iab \big(\Sigma'(\theta_{0, n})\big)^2 \theta_{0, n, x}^2
    \le \max_{[k_\theta, K_\theta]} (\Sigma')^2 \cdot \|\theta_{0, x}\|_{\lab2}^2,
  \end{align*}
  and \eqref{eq:approx:Pn} gives
  \begin{align*}
        y_{n, 2}(0)
    =   1 + \|(P_n v_0)_x\|_{\lab2}^2 + \|(P_n u_0)_{xx}\|_{\lab2}^2
    \le 1 + \|v_{0, x}\|_{\lab2}^2 + \|u_{0, xx}\|_{\lab2}^2
  \end{align*}
  for all $n \in \N$.
  (Here, the regularity requirements $u_0 \in H^2(a, b) \cap \habo$ and $v_0 \in \habo$ in \eqref{eq:main:init} are crucial.)

  \emph{Step 3: Entropy.}
  By \eqref{eq:apriori:psi_x},
  \begin{align*}
    \psi_{n, x}^2 = \frac{D^2(\theta_n)}{\theta_n} \theta_{n, x}^2 = \frac{D(\theta_n) f^2(\theta_n)}{\theta_n f'(\theta_n)} \cdot \frac{D(\theta_n) f'(\theta_n)}{f^2(\theta_n)} \theta_{n, x}^2
    \qquad \text{in } [a, b] \times [0, \infty).
  \end{align*}
  Since $f' > 0$ in $(0, \infty)$, the number $c_8 \defs \max_{\sigma \in [k_\theta, K_\theta]} \frac{D(\sigma) f^2(\sigma)}{\sigma f'(\sigma)}$ is finite,
  and \eqref{eq:apriori:theta} and the entropy estimate \eqref{eq:approx:entropy_bound} imply
  \begin{align}\label{eq:apes:entropy}
        \int_0^t y_{n, 1}(s) \ds
    \le c_8 \left( (b-a) F(\theta_{\min}) + \frac{E_0}{f(1)} \right)
    \qquad \text{for all } t \in [0, \infty) \text{ and } n \in \N.
  \end{align}

  \emph{Step 4: Conclusion.}
  Combining \eqref{eq:apes:gronwall} with Steps~2 and 3, we find $c_9 > 0$ such that
  \begin{align*}
    k_A y_{n, 1} + y_{n, 2} \le A_n y_{n, 1} + y_{n, 2} \le c_9
    \qquad \text{in } [0, \infty) \text{ for all } n \in \N.
  \end{align*}
  As $\theta_{n, x}^2 = \frac{\theta_n}{D^2(\theta_n)} \psi_{n, x}^2$ by \eqref{eq:apriori:psi_x}, \eqref{eq:apriori:theta} yields \eqref{eq:apes:statement}.
  Moreover, integrating \eqref{eq:apes:ode} in time and using \eqref{eq:apes:entropy} once more, we obtain $c_{10} > 0$ with
  \begin{align*}
        2 c_1 \int_0^t \iab \psi_{n, xx}^2
    \le K_A y_{n, 1}(0) + y_{n, 2}(0) + c_7 c_9 \int_0^t y_{n, 1}(s) \ds
    \le c_{10}
    \qquad \text{for all } t \in [0, \infty) \text{ and } n \in \N.
  \end{align*}
  Finally, $\psi_{n, xx} = \Sigma'(\theta_n) \theta_{n, xx} + \Sigma''(\theta_n) \theta_{n, x}^2$, \eqref{eq:apriori:theta} and $\theta_{n, x}^2 = \frac{\theta_n}{D^2(\theta_n)} \psi_{n, x}^2$
  show that there is $c_{11} > 0$ with
  \begin{align*}
    \theta_{n, xx}^2 \le c_{11} \big(\psi_{n, xx}^2 + \psi_{n, x}^4\big)
    \qquad \text{in } [a, b] \times [0, \infty) \text{ for all } n \in \N,
  \end{align*}
  while \eqref{eq:apriori:gn} and the bound $y_{n, 1} \le \frac{c_9}{k_A}$ give
  \begin{align*}
        \iab \psi_{n, x}^4
    \le 9 (b-a) y_{n, 1} \iab \psi_{n, xx}^2
    \le \frac{9 (b-a) c_9}{k_A} \iab \psi_{n, xx}^2
    \qquad \text{in } [0, \infty) \text{ for all } n \in \N.
  \end{align*}
  Together, the last three estimates imply \eqref{eq:apes:dissipation}.
\end{proof}

Finally, we collect further $n$-independent bounds which will be needed for the passage to the limit in Section~\ref{sec:existence}.
Apart from those in Lemma~\ref{lm:apes}, these are bounds for $u_{n, tt}$ and $\theta_{n, t}$ (cf.\ \cite[Theorem~4.3]{BC1}).
\begin{lem}\label{lm:apes:more}
  Let $(u_n, \theta_n)$, $n \in \N$, be as in Proposition~\ref{prop:approx}.
  Then there is $C > 0$ such that for all $n \in \N$ and all $t \in [0, \infty)$,
  \begin{align}\label{eq:apes:sup}
    \|u_n(\cdot, t)\|_{H^2(a, b)} + \|u_{n, t}(\cdot, t)\|_{\hab} + \|u_{n, tt}(\cdot, t)\|_{\lab2} + \|\theta_n(\cdot, t)\|_{\hab} \le C,
  \end{align}
  as well as
  \begin{align}\label{eq:apes:x4}
    \int_0^\infty \iab \theta_{n, x}^4 \le C
  \end{align}
  and
  \begin{align}\label{eq:apes:t}
    \int_t^{t+1} \|\theta_n(\cdot, s)\|_{H^2(a, b)}^2 \ds + \int_t^{t+1} \iab \theta_{n, t}^2 \le C.
  \end{align}
\end{lem}
\begin{proof}
  We let $c_1 > 0$ be as given by Lemma~\ref{lm:apes} (that is, such that \eqref{eq:apes:statement} and \eqref{eq:apes:dissipation} hold with $C$ replaced by $c_1$),
  and set $c_2 \defs \max_{[k_\theta, K_\theta]} f'$ and $c_3 \defs \max_{[k_\theta, K_\theta]} (D + |D'| + f)$.
  Moreover, we fix $n \in \N$.

  By \eqref{eq:approx:energy_bound}, $\|u_{n, t}\|_{\lab2}^2 \le 2 E_0$ and $\|u_{n, x}\|_{\lab2}^2 \le 2 E_0$ in $(0, \infty)$ (with $E_0$ as in \eqref{eq:def_E0}).
  By Poincaré's inequality, also $\|u_n\|_{\lab2}$ is bounded in $(0, \infty)$ independently of $n$.
  Moreover, $\|\theta_n\|_{\lab2} \le \sqrt{b-a} K_\theta$ in $(0, \infty)$ by \eqref{eq:apriori:theta}.
  Together with \eqref{eq:apes:statement}, this bounds all terms in \eqref{eq:apes:sup} except for the one involving $u_{n, tt}$.
  For the latter, we use \remitemref{rem:approx}{rem:approx:i}, $(f(\theta_n))_x = f'(\theta_n) \theta_{n, x}$, \eqref{eq:approx:Pn},
  \eqref{eq:apriori:theta} and \eqref{eq:apes:statement} to obtain
  \begin{align*}
          \|u_{n, tt}\|_{\lab2}
    &\le  \|u_{n, xx}\|_{\lab2} + \big\|P_n \big[ f'(\theta_n) \theta_{n, x} \big]\big\|_{\lab2} \\
    &\le  \|u_{n, xx}\|_{\lab2} + c_2 \|\theta_{n, x}\|_{\lab2}
     \le  (1 + c_2) \sqrt{c_1}
    \qquad \text{in } (0, \infty).
  \end{align*}
  This proves \eqref{eq:apes:sup}.

  Next, as $\theta_n(\cdot, t) \in C^2([a, b])$ with $\theta_{n, x}(\cdot, t) = 0$ on $\{a, b\}$ for all $t \in (0, \infty)$ by \eqref{eq:approx:reg} and \eqref{eq:approx:theta},
  \eqref{eq:apriori:gn} and \eqref{eq:apes:statement} give
  \begin{align*}
          \iab \theta_{n, x}^4
    \le   9 (b-a) \|\theta_{n, x}\|_{\lab2}^2 \|\theta_{n, xx}\|_{\lab2}^2
    \le   9 (b-a) c_1 \iab \theta_{n, xx}^2
    \qquad \text{in } (0, \infty),
  \end{align*}
  so that integrating in time and using \eqref{eq:apes:dissipation} gives
  \begin{align*}
    \int_0^\infty \iab \theta_{n, x}^4 \le 9 (b-a) c_1^2,
  \end{align*}
  and hence \eqref{eq:apes:x4}.

  Finally, as $\theta_n \in C^{2, 1}([a, b] \times [0, \infty))$, we may rewrite the PDE in \eqref{eq:approx:theta} as
  \begin{align*}
    \theta_{n, t} = D(\theta_n) \theta_{n, xx} + D'(\theta_n) \theta_{n, x}^2 - f(\theta_n) u_{n, xt}
    \qquad \text{in } [a, b] \times [0, \infty),
  \end{align*}
  so that \eqref{eq:apriori:theta} implies $\theta_{n, t}^2 \le 3 c_3^2 (\theta_{n, xx}^2 + \theta_{n, x}^4 + u_{n, xt}^2)$ in $[a, b] \times [0, \infty)$.
  Therefore, by \eqref{eq:apes:dissipation}, the estimate just derived and \eqref{eq:apes:statement},
  \begin{align*}
          \int_t^{t+1} \iab \theta_{n, t}^2
    &\le  3 c_3^2 \left( \int_t^{t+1} \iab \theta_{n, xx}^2 + \int_t^{t+1} \iab \theta_{n, x}^4 + \int_t^{t+1} \iab u_{n, xt}^2 \right) \\
    &\le  3 c_3^2 \big( 2 c_1 + 9 (b-a) c_1^2 \big)
    \qquad \text{for all } t \in [0, \infty),
  \end{align*}
  while \eqref{eq:apriori:theta}, \eqref{eq:apes:statement} and \eqref{eq:apes:dissipation} yield
  $\int_t^{t+1} \|\theta_n(\cdot, s)\|_{H^2(a, b)}^2 \ds \le (b-a) K_\theta^2 + 2 c_1$ for all $t \in [0, \infty)$.
  This proves \eqref{eq:apes:t}.
\end{proof}

\section{Existence of solutions}\label{sec:existence}
Throughout this section, $(u_n, \theta_n)$, $n \in \N$, denote the global solutions of the approximate problem given by Proposition~\ref{prop:approx},
and $k_\theta, K_\theta > 0$ are as in \eqref{eq:apriori:theta}.
Following \cite[Section~4.2]{BC1}, we show that a subsequence of $(u_n, \theta_n)_{n \in \N}$ converges to a solution of \eqref{eqf} in the following sense.

\begin{defi}\label{def:solution}
  We call a pair $(u, \theta)$ of functions $u, \theta \colon [a, b] \times [0, \infty) \to \R$ a \emph{global strong solution} of \eqref{eqf} if $u$ and $\theta$ have the regularity in \eqref{eq:main:reg},
  if $\theta > 0$ in $[a, b] \times [0, \infty)$,
  if the wave equation
  \begin{align}\label{eq:sol:u}
    u_{tt} - u_{xx} = - \big(f(\theta)\big)_x
    \qquad \text{a.e.\ in } (a, b) \times (0, \infty)
  \end{align}
  and the heat equation
  \begin{align}\label{eq:sol:theta}
    \begin{cases}
      \theta_t - \big(D(\theta) \theta_x\big)_x = - f(\theta) u_{xt}, & \text{a.e.\ in } (a, b) \times (0, \infty), \\
      \theta_x(a, t) = \theta_x(b, t) = 0,                             & \text{for a.e.\ } t \in (0, \infty),
    \end{cases}
  \end{align}
  hold, and if
  \begin{align}\label{eq:sol:data}
    u(\cdot, 0) = u_0, \quad
    u_t(\cdot, 0) = v_0
    \quad \text{and} \quad
    \theta(\cdot, 0) = \theta_0
    \qquad \text{a.e.\ in } (a, b).
  \end{align}
\end{defi}

\begin{rem}\label{rem:solution}
  Let $u$ and $\theta$ be as in \eqref{eq:main:reg} with $\theta > 0$ in $[a, b] \times [0, \infty)$.
  \begin{enumerate}
    \item\label{rem:solution:i}
      We always identify $u$, $u_t$ and $\theta$ with their continuous representatives in $C^0([0, \infty); \habo)$, $C^0([0, \infty); \lab2)$ and $C^0([0, \infty); \hab) \subset C^0([a, b] \times [0, \infty))$, respectively,
      so that \eqref{eq:sol:data} is meaningful and $u = 0$ on $\{a, b\} \times [0, \infty)$.
    \item\label{rem:solution:ii}
      For a.e.\ $t \in (0, \infty)$, we have $\theta(\cdot, t) \in H^2(a, b) \subset C^1([a, b])$, so that $\theta_x(\cdot, t)$ has well-defined boundary values and
      $\big(f(\theta)\big)_x = f'(\theta) \theta_x$ as well as $\big(D(\theta) \theta_x\big)_x = D(\theta) \theta_{xx} + D'(\theta) \theta_x^2$ a.e.\ in $(a, b)$.
  \end{enumerate}
\end{rem}

We can now pass to the limit $n \to \infty$.

\begin{prop}\label{prop:existence}
  There exists a unique global strong solution $(u, \theta)$ of \eqref{eqf} in the sense of Definition~\ref{def:solution}, and it has the following properties:
  \begin{enumerate}
    \item\label{prop:existence:i}
      With $k_\theta$ and $K_\theta$ as in \eqref{eq:apriori:theta},
      \begin{align}\label{eq:ex:theta_bounds}
        k_\theta \le \theta \le K_\theta
        \qquad \text{in } [a, b] \times [0, \infty).
      \end{align}
    \item\label{prop:existence:ii}
      We have $u_{tt} \in L^\infty(0, \infty; \lab2)$ and $\theta \in C^0([0, \infty); \hab)$.
      For all $t \in [0, \infty)$, $u(\cdot, t) \in H^2(a, b) \cap \habo$, $u_t(\cdot, t) \in \habo$ and $\theta(\cdot, t) \in \hab$.
      Moreover, there is $C > 0$ such that
      \begin{align}\label{eq:ex:apes}
        \iab \theta_x^2(\cdot, t) + \iab u_{xt}^2(\cdot, t) + \iab u_{xx}^2(\cdot, t) \le C
        \qquad \text{for all } t \in [0, \infty),
      \end{align}
      as well as
      \begin{align}\label{eq:ex:dissipation}
        \int_0^\infty \iab \theta_{xx}^2 \le C
      \end{align}
      and
      \begin{align}\label{eq:ex:theta_t}
        \int_t^{t+1} \iab \theta_t^2 \le C
        \qquad \text{for all } t \in [0, \infty).
      \end{align}
      Finally, for all $s, t \in [0, \infty)$ with $s \le t$,
      \begin{align}\label{eq:ex:ddt}
        \iab \theta_x^2(\cdot, t) - \iab \theta_x^2(\cdot, s) = - 2 \int_s^t \iab \theta_{xx} \theta_t.
      \end{align}
    \item\label{prop:existence:iii}
      The energy identity
      \begin{align}\label{eq:ex:energy}
        \frac12 \iab u_t^2(\cdot, t) + \frac12 \iab u_x^2(\cdot, t) + \iab \theta(\cdot, t) = E_0
        \qquad \text{for all } t \in [0, \infty)
      \end{align}
      holds, where $E_0$ is as in \eqref{eq:def_E0}.
    \item\label{prop:existence:iv}
      With $F$ as in \eqref{eq:def_F}, the entropy identity
      \begin{align}\label{eq:ex:entropy}
        \iab F(\theta(\cdot, t)) + \int_0^t \iab \frac{D(\theta) f'(\theta)}{f^2(\theta)} \theta_x^2 = \iab F(\theta_0)
        \qquad \text{for all } t \in [0, \infty)
      \end{align}
      and the entropy estimate
      \begin{align}\label{eq:ex:entropy_bound}
        \int_0^\infty \iab \frac{D(\theta) f'(\theta)}{f^2(\theta)} \theta_x^2 \le (b-a) F(\theta_{\min}) + \frac{E_0}{f(1)}
      \end{align}
      hold.
      In particular, $\theta_x \in L^2((a, b) \times (0, \infty))$.
    \item\label{prop:existence:v}
      Let $T \in (0, \infty)$ and $K \ge 1$.
      Then there is $C > 0$ with the following property:
      If $(\tilde u, \tilde \theta)$ is a global strong solution of \eqref{eqf} in the sense of Definition~\ref{def:solution} with $(u_0, v_0, \theta_0)$ replaced by some $(\tilde u_0, \tilde v_0, \tilde \theta_0)$ fulfilling \eqref{eq:main:init}
      and if \eqref{eq:unique:K} holds for $(u, \theta)$ and $(\tilde u, \tilde \theta)$, then
      \begin{align}\label{eq:ex:cont_dep}
        &\pe  \|(u - \tilde u)_x(\cdot, t)\|_{\lab2} + \|(u - \tilde u)_t(\cdot, t)\|_{\lab2} + \|(\theta - \tilde \theta)(\cdot, t)\|_{\lab2} \notag \\
        &\le  C \big( \|(u_0 - \tilde u_0)_x\|_{\lab2} + \|v_0 - \tilde v_0\|_{\lab2} + \|\theta_0 - \tilde \theta_0\|_{\lab2} \big)
      \end{align}
      for all $t \in [0, T]$.
  \end{enumerate}
\end{prop}
\begin{proof}
  As the arguments are rather standard, we only sketch the main steps (cf.\ also \cite[Section~4.2]{BC1}).

  \emph{Step 1: Convergence.}
  Let $T \in (0, \infty)$.
  By \eqref{eq:apes:sup} and \eqref{eq:apes:t} (applied to finitely many intervals of length $1$ covering $(0, T)$),
  $(u_n)_{n \in \N}$, $(u_{n, t})_{n \in \N}$ and $(u_{n, tt})_{n \in \N}$ are bounded in $L^\infty(0, T; H^2(a, b) \cap \habo)$, $L^\infty(0, T; \habo)$ and $L^\infty(0, T; \lab2)$, respectively,
  while $(\theta_n)_{n \in \N}$ is bounded in $L^\infty(0, T; \hab) \cap L^2(0, T; H^2(a, b))$ and $(\theta_{n, t})_{n \in \N}$ is bounded in $L^2(0, T; \lab2)$.
  As the embeddings of $H^2(a, b) \cap \habo$ into $\habo$, of $\habo$ into $\lab2$, of $H^2(a, b)$ into $\hab$ and of $\hab$ into $C^0([a, b])$ are compact
  (cf.\ \cite[Section~5.7]{Evans} and the Arzelà--Ascoli theorem),
  the Aubin--Lions lemma (cf.\ \cite[Corollary~4]{SimonCompactSets1987}), weak compactness in Hilbert spaces and a diagonal argument (with respect to $T \in \N$) provide $(n_j)_{j \in \N} \subset \N$ with $n_j \to \infty$ as $j \to \infty$ and functions $u, \theta$ such that
  \begin{alignat}{2}
    u_n           &\rightarrow u              &&\qquad \text{in $C^0([0, T]; \habo)$}, \label{eq:ex:conv} \\
    u_n           &\rightharpoonup u          &&\qquad \text{in $L^2(0, T; H^2(a, b))$}, \label{eq:ex:conv:u_weak} \\
    u_{n, t}      &\rightarrow u_t            &&\qquad \text{in $C^0([0, T]; \lab2)$}, \label{eq:ex:conv:ut} \\
    u_{n, t}      &\rightharpoonup u_t        &&\qquad \text{in $L^2(0, T; \habo)$}, \label{eq:ex:conv:ut_weak} \\
    u_{n, tt}     &\rightharpoonup u_{tt}     &&\qquad \text{in $L^2((a, b) \times (0, T))$}, \label{eq:ex:conv:utt} \\
    \theta_n      &\rightarrow \theta         &&\qquad \text{in $C^0([a, b] \times [0, T])$ and in $L^2(0, T; \hab)$}, \label{eq:ex:conv:theta} \\
    \theta_n      &\rightharpoonup \theta     &&\qquad \text{in $L^2(0, T; H^2(a, b))$}, \label{eq:ex:conv:theta_weak} \\
    \theta_{n, t} &\rightharpoonup \theta_t   &&\qquad \text{in $L^2((a, b) \times (0, T))$} \label{eq:ex:conv:theta_t}
  \end{alignat}
  as $n = n_j \to \infty$ for all $T \in (0, \infty)$, where the limits of the derivatives are identified by means of convergence in the sense of distributions.
  Moreover, since $D$, $D'$, $f$, $f'$, $F$ and $\frac{D f'}{f^2}$ are uniformly continuous on $[k_\theta, K_\theta]$,
  \eqref{eq:apriori:theta} and \eqref{eq:ex:conv:theta} imply that $D(\theta_n) \to D(\theta)$, $D'(\theta_n) \to D'(\theta)$, $f(\theta_n) \to f(\theta)$ etc.\ in $C^0([a, b] \times [0, T])$ as $n = n_j \to \infty$ for all $T \in (0, \infty)$.

  \emph{Step 2: Bounds.}
  Pointwise convergence and \eqref{eq:apriori:theta} imply \eqref{eq:ex:theta_bounds}.
  For fixed $t \in [0, \infty)$, the sequences $(u_n(\cdot, t))_{n \in \N}$, $(u_{n, t}(\cdot, t))_{n \in \N}$ and $(\theta_n(\cdot, t))_{n \in \N}$ are bounded in $H^2(a, b) \cap \habo$, $\habo$ and $\hab$, respectively, by \eqref{eq:apes:sup}
  and converge in $\habo$, $\lab2$ and $C^0([a, b])$, respectively, by \eqref{eq:ex:conv}, \eqref{eq:ex:conv:ut} and \eqref{eq:ex:conv:theta}.
  Thus, $u(\cdot, t) \in H^2(a, b) \cap \habo$, $u_t(\cdot, t) \in \habo$ and $\theta(\cdot, t) \in \hab$,
  and \eqref{eq:ex:apes} follows from \eqref{eq:apes:statement} by weak lower semicontinuity of the norms.
  Likewise, \eqref{eq:ex:dissipation} and \eqref{eq:ex:theta_t} follow from \eqref{eq:apes:dissipation}, \eqref{eq:apes:t}, \eqref{eq:ex:conv:theta_weak} and \eqref{eq:ex:conv:theta_t},
  and \eqref{eq:apes:sup} and \eqref{eq:ex:conv:utt} imply $u_{tt} \in L^\infty(0, \infty; \lab2)$.
  Together with \eqref{eq:ex:conv}--\eqref{eq:ex:conv:theta_t}, these bounds show that $u$ and $\theta$ have the regularity required in \eqref{eq:main:reg}, except possibly for $\theta \in C^0([0, \infty); \hab)$.

  \emph{Step 3: The equations.}
  Let $T \in (0, \infty)$ and $\varphi \in L^2((a, b) \times (0, T))$.
  By \remitemref{rem:approx}{rem:approx:i} and as $P_n$ is self-adjoint in $\lab2$,
  $\int_0^T \iab (u_{n, tt} - u_{n, xx}) \varphi = - \int_0^T \iab f'(\theta_n) \theta_{n, x} P_n \varphi$ for all $n \in \N$,
  and $P_n \varphi \to \varphi$ in $L^2((a, b) \times (0, T))$ by Lebesgue's theorem.
  Passing to the limit by means of Step~1 yields \eqref{eq:sol:u} (cf.\ \remitemref{rem:solution}{rem:solution:ii}).
  Similarly, for $\varphi \in L^\infty((a, b) \times (0, T))$, we may pass to the limit in
  \begin{align*}
    \int_0^T \iab \theta_{n, t} \varphi = \int_0^T \iab \Big( D(\theta_n) \theta_{n, xx} + D'(\theta_n) \theta_{n, x}^2 - f(\theta_n) u_{n, xt} \Big) \varphi,
  \end{align*}
  noting that $\theta_{n, x}^2 \to \theta_x^2$ in $L^1((a, b) \times (0, T))$ by \eqref{eq:ex:conv:theta}, which yields the PDE in \eqref{eq:sol:theta}.
  Finally, $w \mapsto (w_x(a, \cdot), w_x(b, \cdot))$ is a bounded linear map from $L^2(0, T; H^2(a, b))$ to $(L^2(0, T))^2$ and hence weakly continuous,
  so that $\theta_{n, x} = 0$ on $\{a, b\}$ and \eqref{eq:ex:conv:theta_weak} imply $\theta_x(a, t) = \theta_x(b, t) = 0$ for a.e.\ $t \in (0, T)$.

  \emph{Step 4: Continuity of $\theta$ in $\hab$.}
  Let $T \in (0, \infty)$.
  By Step~3, $\theta_x \in L^2(0, T; \habo)$, and integrations by parts show that its weak time derivative, as a function with values in the dual space $H^{-1}(a, b)$ of $\habo$,
  is given by $\zeta \mapsto - \iab \theta_t \zeta_x$ and hence belongs to $L^2(0, T; H^{-1}(a, b))$.
  Therefore, \cite[Section~5.9.2, Theorem~3]{Evans} asserts that $\theta_x$ has a representative in $C^0([0, T]; \lab2)$ (which, by the continuity of $\theta$, is the weak derivative of $\theta(\cdot, t)$ for all $t \in [0, T]$)
  and that $t \mapsto \iab \theta_x^2(\cdot, t)$ is absolutely continuous with $\ddt \iab \theta_x^2 = - 2 \iab \theta_t \theta_{xx}$ a.e.\ in $(0, T)$.
  Hence, $\theta \in C^0([0, \infty); \hab)$ and \eqref{eq:ex:ddt} holds.

  \emph{Step 5: Initial data, energy and entropy.}
  By \eqref{eq:approx:data}, \eqref{eq:ex:conv}, \eqref{eq:ex:conv:ut}, \eqref{eq:ex:conv:theta} and \eqref{eq:approx:theta0_props}, we have
  \begin{align*}
    u(\cdot, 0)      &= \lim_{j \to \infty} P_{n_j} u_0 = u_0, \\
    u_t(\cdot, 0)    &= \lim_{j \to \infty} P_{n_j} v_0 = v_0, \\
    \theta(\cdot, 0) &= \lim_{j \to \infty} \theta_{0, n_j} = \theta_0,
  \end{align*}
  so that $(u, \theta)$ is a global strong solution of \eqref{eqf} in the sense of Definition~\ref{def:solution}.
  Moreover, for each $t \in [0, \infty)$, the left-hand side of \eqref{eq:approx:energy} converges by \eqref{eq:ex:conv}, \eqref{eq:ex:conv:ut} and \eqref{eq:ex:conv:theta} to that of \eqref{eq:ex:energy};
  as it does not depend on $t$ and the limit at $t = 0$ equals $E_0$, \eqref{eq:ex:energy} follows.
  Similarly, integrating \eqref{eq:approx:entropy} in time and passing to the limit by means of Step~1 and $\theta_{n, x} \to \theta_x$ in $L^2((a, b) \times (0, t))$ gives \eqref{eq:ex:entropy},
  and \eqref{eq:ex:entropy_bound} follows from \eqref{eq:approx:entropy_bound}.
  As $\frac{D f'}{f^2}$ is continuous and positive in $(0, \infty)$, this together with \eqref{eq:ex:theta_bounds} implies $\theta_x \in L^2((a, b) \times (0, \infty))$.

  \emph{Step 6: Uniqueness and continuous dependence.}
  Let $(u^{(1)}, \theta^{(1)})$ and $(u^{(2)}, \theta^{(2)})$ be global strong solutions of \eqref{eqf} in the sense of Definition~\ref{def:solution} and let $T \in (0, \infty)$.
  Multiplying \eqref{eq:sol:u} by $\varphi \in \habo$ and integrating by parts shows that both satisfy \eqref{eq:unique:u} with $V = \habo$.
  Together with \eqref{eq:main:reg}, \eqref{eq:sol:theta} and \eqref{eq:sol:data}, this shows that the assumptions of Lemma~\ref{lm:unique}, in particular \eqref{eq:unique:reg}, are fulfilled with $V = \habo$
  (where a suitable $K$ exists by \eqref{eq:main:reg} and as $\theta^{(j)}$ is continuous and positive), so that they coincide in $[a, b] \times [0, T]$.
  As $T \in (0, \infty)$ was arbitrary, the solution is unique.
  Likewise, \eqref{eq:ex:cont_dep} follows from Lemma~\ref{lm:unique} (applied with $V = \habo$).
\end{proof}

Our first main result is now a direct consequence of Proposition~\ref{prop:existence}.
\begin{proof}[Proof of Theorem~\ref{th:main}]
  The notion of solution in Theorem~\ref{th:main} coincides with that in Definition~\ref{def:solution} (cf.\ \remitemref{rem:solution}{rem:solution:i}),
  so that Proposition~\ref{prop:existence} provides exactly one such solution.
  Moreover, \ref{th:main:i} follows from \eqref{eq:ex:theta_bounds}, \ref{th:main:ii} from \eqref{eq:ex:energy} and \eqref{eq:def_E0},
  and \ref{th:main:iii} from \eqref{eq:ex:entropy}, as $D$ and $f'$ are positive.
  Finally, \ref{th:main:iv} is contained in \propitemref{prop:existence}{prop:existence:v}.
\end{proof}

\section{Large-time asymptotics}\label{sec:asymptotics}
In this section, we prove Theorem~\ref{th:asymptotics}, that is, we show that the solution constructed in Proposition~\ref{prop:existence} approaches a flat string at rest with spatially homogeneous temperature as $t \to \infty$.
For $D \equiv 1$ and linear $f$, convergence to equilibrium has been shown in \cite[Theorem~1.1]{BC2} by identifying the $\omega$-limit sets of the semiflow generated by \eqref{eqf}. This approach uses uniqueness and continuous dependence on the initial data (cf.\ \cite[Proposition~5.1 and Corollary~5.2]{BC2}; see also \cite[Section~6.2]{BiesEtAlMultidimensional2026} for the multidimensional case).
We follow a slightly different path and directly pass to the limit in the time shifts $(u(\cdot, t_k + \cdot), \theta(\cdot, t_k + \cdot))$ on $[a, b] \times [0, 1]$ for sequences $t_k \to \infty$;
the uniform-in-time bounds from Section~\ref{sec:apriori} (cf.\ \propitemref{prop:existence}{prop:existence:ii}) make these time shifts precompact in sufficiently strong topologies.
As in \cite{BC2}, the finiteness of the entropy production, which here implies $\theta_x \in L^2((a, b) \times (0, \infty))$ (cf.\ \propitemref{prop:existence}{prop:existence:iv}),
ensures that the limits of the time-shifted temperatures are spatially homogeneous;
testing the equations in \eqref{eqf} then shows that the limits of the time-shifted displacements and velocities vanish.
\begin{lem}\label{lm:asy:shift}
  Let $(u, \theta)$ be the global strong solution of \eqref{eqf} given by Proposition~\ref{prop:existence}, where we use the continuous representatives (cf.\ \remitemref{rem:solution}{rem:solution:i}),
  let $\theta_\infty$ be as in \eqref{eq:def_theta_infty} and let $(t_k)_{k \in \N} \subset [0, \infty)$ be such that $t_k \to \infty$ as $k \to \infty$.
  Then there is a subsequence $(t_{k_j})_{j \in \N}$ of $(t_k)_{k \in \N}$ such that, as $j \to \infty$,
  \begin{align}\label{eq:asy:shift}
    u(\cdot, t_{k_j}) \to 0 \text{ in } \habo, \quad
    u_t(\cdot, t_{k_j}) \to 0 \text{ in } \lab2
    \quad \text{and} \quad
    \theta(\cdot, t_{k_j}) \to \theta_\infty \text{ in } C^0([a, b]).
  \end{align}
\end{lem}
\begin{proof}
  By \eqref{eq:ex:apes}, \eqref{eq:ex:energy}, \eqref{eq:ex:theta_bounds}, \eqref{eq:ex:theta_t} and \propitemref{prop:existence}{prop:existence:ii}, there is $c_1 > 0$ such that
  \begin{align}\label{eq:asy:shift:c1}
    \begin{cases}
      \|u(\cdot, t)\|_{H^2(a, b)} + \|u_t(\cdot, t)\|_{\hab} + \|\theta(\cdot, t)\|_{\hab} + \int_t^{t+1} \iab \theta_t^2 \le c_1 & \text{for all } t \in [0, \infty), \\
      \|u_{tt}(\cdot, t)\|_{\lab2} \le c_1                                                                                 & \text{for a.e.\ } t \in (0, \infty).
    \end{cases}
  \end{align}
  Moreover, with $k_\theta$ and $K_\theta$ as in \eqref{eq:apriori:theta}, we set $c_2 \defs \max_{[k_\theta, K_\theta]} (D + |f'|)$.
  For $k \in \N$, we define the time-shifted functions
  \begin{align*}
    u^{(k)}(\cdot, t) \defs u(\cdot, t_k + t)
    \quad \text{and} \quad
    \theta^{(k)}(\cdot, t) \defs \theta(\cdot, t_k + t)
    \qquad \text{for } t \in [0, 1].
  \end{align*}
  By Definition~\ref{def:solution}, $(u^{(k)}, \theta^{(k)})$ solves \eqref{eqf} a.e.\ in $(a, b) \times (0, 1)$ for all $k \in \N$.

  \emph{Step 1: Compactness.}
  By \eqref{eq:asy:shift:c1}, the sequences $(u^{(k)})_{k \in \N}$, $(u^{(k)}_t)_{k \in \N}$ and $(u^{(k)}_{tt})_{k \in \N}$ are bounded
  in $L^\infty(0, 1; H^2(a, b) \cap \habo)$, in $L^\infty(0, 1; \habo)$ and in $L^\infty(0, 1; \lab2)$, respectively,
  while $(\theta^{(k)})_{k \in \N}$ is bounded in $L^\infty(0, 1; \hab)$ and $(\theta^{(k)}_t)_{k \in \N}$ is bounded in $L^2(0, 1; \lab2)$.
  As the embeddings of $H^2(a, b) \cap \habo$ into $\habo$, of $\habo$ into $\lab2$ and of $\hab$ into $C^0([a, b])$ are compact,
  the Aubin--Lions lemma (cf.\ \cite[Corollary~4]{SimonCompactSets1987}) allows us to assume (upon passing to a subsequence, which we do not relabel) that there is
  $(\wh u, \wh v, \wh \theta) \in C^0([0, 1]; \habo \times \lab2 \times C^0([a, b]))$ such that
  \begin{align}\label{eq:asy:shift:conv}
    (u^{(k)}, u^{(k)}_t, \theta^{(k)}) \to (\wh u, \wh v, \wh \theta)
    \qquad \text{in } C^0([0, 1]; \habo \times \lab2 \times C^0([a, b]))
  \end{align}
  as $k \to \infty$.
  Since $(u^{(k)}_t(\cdot, t))_{k \in \N}$ is bounded in $\habo$ for each $t \in [0, 1]$ and $\habo$ is weakly closed in $\hab$,
  we have $\wh v(\cdot, t) \in \habo$ for all $t \in [0, 1]$.
  Moreover, $k_\theta \le \wh \theta \le K_\theta$ in $[a, b] \times [0, 1]$ by \eqref{eq:ex:theta_bounds}.

  \emph{Step 2: Spatial homogeneity of the limit temperature.}
  As $\theta_x \in L^2((a, b) \times (0, \infty))$ by \propitemref{prop:existence}{prop:existence:iv},
  \begin{align*}
    \int_0^1 \iab \big(\theta^{(k)}_x\big)^2 = \int_{t_k}^{t_k+1} \iab \theta_x^2 \le \int_{t_k}^\infty \iab \theta_x^2 \to 0
    \qquad \text{as } k \to \infty.
  \end{align*}
  Hence, for $\eta \in C_c^\infty((0, 1))$ and $\zeta \in C_c^\infty((a, b))$,
  \begin{align*}
        \int_0^1 \eta(t) \iab \wh \theta(\cdot, t) \zeta_x \dt
    =   \lim_{k \to \infty} \int_0^1 \eta(t) \iab \theta^{(k)}(\cdot, t) \zeta_x \dt
    =   - \lim_{k \to \infty} \int_0^1 \eta(t) \iab \theta^{(k)}_x(\cdot, t) \zeta \dt
    =   0.
  \end{align*}
  As $t \mapsto \iab \wh \theta(\cdot, t) \zeta_x$ is continuous, this implies $\iab \wh \theta(\cdot, t) \zeta_x = 0$ for all $t \in [0, 1]$ and $\zeta \in C_c^\infty((a, b))$,
  so that the continuous function $\wh \theta(\cdot, t)$ is constant for each $t \in [0, 1]$ by the fundamental lemma of the calculus of variations.
  That is, there is $\theta_\star \in C^0([0, 1])$ with $k_\theta \le \theta_\star \le K_\theta$ and $\wh \theta(x, t) = \theta_\star(t)$ for all $(x, t) \in [a, b] \times [0, 1]$.

  \emph{Step 3: Vanishing of the limit velocity.}
  Let $\zeta \in C^\infty([a, b])$ and $\eta \in C_c^\infty((0, 1))$, and set $\varphi(x, t) \defs \zeta(x) \eta(t)$.
  Multiplying the PDE in \eqref{eq:sol:theta} by $\varphi$, integrating by parts in $t$ and $x$ (cf.\ \eqref{eq:main:reg}) and using $(f(\theta))_x = f'(\theta) \theta_x$ (cf.\ \remitemref{rem:solution}{rem:solution:ii}), we obtain
  \begin{align*}
          - \int_0^1 \iab \theta^{(k)} \varphi_t
    &=    - \int_0^1 \iab D(\theta^{(k)}) \theta^{(k)}_x \varphi_x
          + \int_0^1 \iab u^{(k)}_t f'(\theta^{(k)}) \theta^{(k)}_x \varphi
          + \int_0^1 \iab u^{(k)}_t f(\theta^{(k)}) \varphi_x
  \end{align*}
  for all $k \in \N$, where the boundary terms vanish as $\theta_x = 0$ on $\{a, b\}$ and $u_t(\cdot, t) \in \habo$ for a.e.\ $t \in (0, \infty)$.
  Since $\|u^{(k)}_t(\cdot, t)\|_{\lab2} \le \sqrt{2 E_0}$ for all $t \in [0, 1]$ and $k \in \N$ by \eqref{eq:ex:energy} and the positivity of $\theta$,
  the Cauchy--Schwarz inequality and Step~2 show that the first two terms on the right-hand side are bounded by
  \begin{align*}
    c_2 \left( \|\varphi_x\|_{L^2((a, b) \times (0, 1))} + \sqrt{2 E_0} \|\varphi\|_{L^\infty((a, b) \times (0, 1))} \right) \left( \int_0^1 \iab \big(\theta^{(k)}_x\big)^2 \right)^{\frac12}
    \to 0
    \qquad \text{as } k \to \infty.
  \end{align*}
  Moreover, $f(\theta^{(k)}) \to f(\wh \theta) = f(\theta_\star)$ uniformly in $[a, b] \times [0, 1]$ by \eqref{eq:asy:shift:conv}, as $f$ is uniformly continuous on $[k_\theta, K_\theta]$.
  Together with \eqref{eq:asy:shift:conv}, we conclude
  \begin{align}\label{eq:asy:shift:heat}
    - \iab \zeta \int_0^1 \theta_\star \eta_t = \int_0^1 f(\theta_\star(t)) \eta(t) \iab \wh v(\cdot, t) \zeta_x \dt
    \qquad \text{for all } \zeta \in C^\infty([a, b]) \text{ and } \eta \in C_c^\infty((0, 1)).
  \end{align}
  For $\zeta \equiv 1$, the right-hand side vanishes, so that $\int_0^1 \theta_\star \eta_t = 0$ for all $\eta \in C_c^\infty((0, 1))$;
  as $\theta_\star$ is continuous, it is thus constant in $[0, 1]$.
  Consequently, the left-hand side of \eqref{eq:asy:shift:heat} vanishes for all $\zeta$ and $\eta$.
  Since $f(\theta_\star) \ge f(k_\theta) > 0$ and $t \mapsto \iab \wh v(\cdot, t) \zeta_x$ is continuous, we infer $\iab \wh v(\cdot, t) \zeta_x = 0$
  for all $t \in [0, 1]$ and $\zeta \in C^\infty([a, b])$.
  That is, $\wh v_x(\cdot, t) = 0$, and as $\wh v(\cdot, t) \in \habo$, we conclude $\wh v(\cdot, t) = 0$ for all $t \in [0, 1]$
  (cf.\ also the end of the proof of \cite[Theorem~1.1]{BC2}).

  \emph{Step 4: Vanishing of the limit displacement.}
  As $u \in C^1([0, \infty); \lab2)$ by \eqref{eq:main:reg}, Steps~1 and 3 imply
  \begin{align*}
          \|u^{(k)}(\cdot, t) - u^{(k)}(\cdot, 0)\|_{\lab2}
    \le   \int_0^t \|u^{(k)}_t(\cdot, \sigma)\|_{\lab2} \diff\sigma
    \to   \int_0^t \|\wh v(\cdot, \sigma)\|_{\lab2} \diff\sigma
    =     0
    \qquad \text{as } k \to \infty
  \end{align*}
  for all $t \in [0, 1]$, and thus also $\wh u(\cdot, t) = \wh u(\cdot, 0)$ for all $t \in [0, 1]$.

  Next, let $\eta \in C_c^\infty((0, 1))$ with $\int_0^1 \eta = 1$ and $\zeta \in C_c^\infty((a, b))$.
  Multiplying \eqref{eq:sol:u} by $\varphi(x, t) \defs \zeta(x) \eta(t)$, integrating by parts twice in $t$ and once in $x$ (cf.\ \eqref{eq:main:reg}) and using $(f(\theta))_x = f'(\theta) \theta_x$ gives
  \begin{align*}
          \int_0^1 \iab u^{(k)} \zeta \eta_{tt} + \int_0^1 \iab u^{(k)}_x \zeta_x \eta
    =     - \int_0^1 \iab f'(\theta^{(k)}) \theta^{(k)}_x \zeta \eta
    \qquad \text{for all } k \in \N,
  \end{align*}
  and the right-hand side is bounded by $c_2 \|\zeta \eta\|_{L^2((a, b) \times (0, 1))} (\int_0^1 \iab (\theta^{(k)}_x)^2)^{\frac12}$, which tends to $0$ as $k \to \infty$ by Step~2.
  As $u^{(k)} \to \wh u$ in $C^0([0, 1]; \habo)$, $\wh u(\cdot, t) = \wh u(\cdot, 0)$ for $t \in [0, 1]$,
  $\int_0^1 \eta_{tt} = 0$ and $\int_0^1 \eta = 1$, we infer
  \begin{align*}
    \iab \wh u_x(\cdot, 0) \zeta_x = 0
    \qquad \text{for all } \zeta \in C_c^\infty((a, b)).
  \end{align*}
  By density, this holds for all $\zeta \in \habo$, and taking $\zeta = \wh u(\cdot, 0) \in \habo$ shows $\wh u_x(\cdot, 0) = 0$ and hence $\wh u(\cdot, 0) = 0$.
  Thus, $\wh u \equiv 0$ in $[a, b] \times [0, 1]$.

  \emph{Step 5: Identification of the limit temperature.}
  By Steps~1--4, $u(\cdot, t_k) = u^{(k)}(\cdot, 0) \to 0$ in $\habo$, $u_t(\cdot, t_k) = u^{(k)}_t(\cdot, 0) \to 0$ in $\lab2$ and $\theta(\cdot, t_k) = \theta^{(k)}(\cdot, 0) \to \theta_\star$ in $C^0([a, b])$ as $k \to \infty$.
  Hence, \eqref{eq:ex:energy} implies
  \begin{align*}
        E_0
    =   \lim_{k \to \infty} \left( \frac12 \iab u_t^2(\cdot, t_k) + \frac12 \iab u_x^2(\cdot, t_k) + \iab \theta(\cdot, t_k) \right)
    =   (b-a) \theta_\star,
  \end{align*}
  that is, $\theta_\star = \frac{E_0}{b-a} = \theta_\infty$ by \eqref{eq:def_E0} and \eqref{eq:def_theta_infty}.
  This proves \eqref{eq:asy:shift} along the subsequence chosen in Step~1.
\end{proof}

From Lemma~\ref{lm:asy:shift}, we now derive convergence of the whole trajectory, also in stronger norms.
\begin{lem}\label{lm:asy:all}
  Let $(u, \theta)$ and $\theta_\infty$ be as in Lemma~\ref{lm:asy:shift}.
  Then, as $t \to \infty$,
  \begin{alignat}{2}
    u(\cdot, t)      &\rightarrow 0             &&\qquad \text{in $C^1([a, b])$}, \label{eq:asy:all} \\
    u(\cdot, t)      &\rightharpoonup 0         &&\qquad \text{in $H^2(a, b)$}, \label{eq:asy:all:u_weak} \\
    u_t(\cdot, t)    &\rightarrow 0             &&\qquad \text{in $C^0([a, b])$}, \label{eq:asy:all:ut} \\
    u_t(\cdot, t)    &\rightharpoonup 0         &&\qquad \text{in $\hab$}, \label{eq:asy:all:ut_weak} \\
    \theta(\cdot, t) &\rightarrow \theta_\infty &&\qquad \text{in $C^0([a, b])$ and in $\hab$}. \label{eq:asy:all:theta}
  \end{alignat}
\end{lem}
\begin{proof}
  By \eqref{eq:ex:apes}, \eqref{eq:ex:energy} and \eqref{eq:ex:theta_t}, there is $c_1 > 0$ such that
  \begin{align}\label{eq:asy:all:c1}
    \|u(\cdot, t)\|_{H^2(a, b)} + \|u_t(\cdot, t)\|_{\hab} + \int_t^{t+1} \iab \theta_t^2 \le c_1
    \qquad \text{for all } t \in [0, \infty).
  \end{align}
  Moreover, we let $c_2 \ge 1$ be such that \eqref{eq:gn:statement} holds for $r = 2$ with $C$ replaced by $c_2$ (cf.\ Lemma~\ref{lm:gn}).

  \emph{Step 1: Convergence in $\habo \times \lab2 \times C^0([a, b])$.}
  If $\|u_x(\cdot, t)\|_{\lab2} + \|u_t(\cdot, t)\|_{\lab2} + \|\theta(\cdot, t) - \theta_\infty\|_{C^0([a, b])} \to 0$ as $t \to \infty$ did not hold,
  there would be $\eps > 0$ and $(t_k)_{k \in \N} \subset [0, \infty)$ with $t_k \to \infty$ as $k \to \infty$ such that
  $\|u_x(\cdot, t_k)\|_{\lab2} + \|u_t(\cdot, t_k)\|_{\lab2} + \|\theta(\cdot, t_k) - \theta_\infty\|_{C^0([a, b])} \ge \eps$ for all $k \in \N$,
  contradicting Lemma~\ref{lm:asy:shift}.

  \emph{Step 2: Uniform convergence of $u$, $u_x$ and $u_t$.}
  Lemma~\ref{lm:gn} (with $r = 2$) and \eqref{eq:asy:all:c1} imply
  \begin{align*}
    &\pe  \|u_x(\cdot, t)\|_{\lab\infty} + \|u_t(\cdot, t)\|_{\lab\infty} \\
    &\le  c_2 c_1^{\frac12} \left( \|u_x(\cdot, t)\|_{\lab2}^{\frac12} + \|u_t(\cdot, t)\|_{\lab2}^{\frac12} \right)
          + c_2 \left( \|u_x(\cdot, t)\|_{\lab2} + \|u_t(\cdot, t)\|_{\lab2} \right)
  \end{align*}
  for all $t \in [0, \infty)$, and the right-hand side tends to $0$ as $t \to \infty$ by Step~1.
  As moreover $\|u(\cdot, t)\|_{\lab\infty} \le \sqrt{b-a} \|u_x(\cdot, t)\|_{\lab2}$,
  we conclude \eqref{eq:asy:all} and \eqref{eq:asy:all:ut}.

  \emph{Step 3: Convergence of $\theta_x$.}
  For $t \ge 1$ and $s \in [t-1, t]$, \eqref{eq:ex:ddt}, the Cauchy--Schwarz inequality and \eqref{eq:asy:all:c1} give
  \begin{align*}
          \iab \theta_x^2(\cdot, t)
    &\le  \iab \theta_x^2(\cdot, s) + 2 \left( \int_{t-1}^t \iab \theta_{xx}^2 \right)^{\frac12} \left( \int_{t-1}^t \iab \theta_t^2 \right)^{\frac12} \\
    &\le  \iab \theta_x^2(\cdot, s) + 2 c_1^{\frac12} \left( \int_{t-1}^\infty \iab \theta_{xx}^2 \right)^{\frac12}.
  \end{align*}
  Integrating over $s \in (t-1, t)$ shows that $\iab \theta_x^2(\cdot, t)$ is bounded by $\int_{t-1}^\infty \iab \theta_x^2 + 2 c_1^{\frac12} (\int_{t-1}^\infty \iab \theta_{xx}^2)^{\frac12}$,
  which tends to $0$ as $t \to \infty$ since $\theta_x, \theta_{xx} \in L^2((a, b) \times (0, \infty))$ by \propitemref{prop:existence}{prop:existence:iv} and \eqref{eq:ex:dissipation}.
  Together with Step~1, this implies \eqref{eq:asy:all:theta}.

  \emph{Step 4: Weak convergence.}
  By \eqref{eq:asy:all:c1}, $\{\, u(\cdot, t) \mid t \ge 0 \,\}$ and $\{\, u_t(\cdot, t) \mid t \ge 0 \,\}$ are bounded in $H^2(a, b)$ and $\hab$, respectively,
  so that Step~1 identifies all possible weak limits along sequences $t_k \to \infty$ and thus implies \eqref{eq:asy:all:u_weak} and \eqref{eq:asy:all:ut_weak}.
\end{proof}

Finally, Proposition~\ref{prop:existence} and Lemma~\ref{lm:asy:all} contain our second main result.
\begin{proof}[Proof of Theorem~\ref{th:asymptotics}]
  As shown in the proof of Theorem~\ref{th:main}, the solution given there coincides with the one constructed in Proposition~\ref{prop:existence}.
  Thus, \ref{th:asymptotics:i} follows from \eqref{eq:ex:theta_bounds}, \eqref{eq:ex:apes}, \eqref{eq:ex:dissipation}, \eqref{eq:ex:energy}, \eqref{eq:ex:theta_t} and \propitemref{prop:existence}{prop:existence:ii} and \ref{prop:existence:iv},
  and \eqref{eq:asy:statement} in~\ref{th:asymptotics:ii} is contained in \eqref{eq:asy:all}--\eqref{eq:asy:all:theta}.
\end{proof}

\section*{Funding}
This research did not receive any specific grant from funding agencies in the public, commercial, or not-for-profit sectors.

\section*{Declaration of generative AI and AI-assisted technologies \\ in the manuscript preparation process}
The authors used Claude Opus~5.5 and Claude Fable~5.2 (Anthropic) as well as GPT-6.1 Sol (\mbox{OpenAI}) to prepare this manuscript.
The research questions, the overall strategy and the key ideas of the proofs were developed by the authors;
this includes, in particular, the Moser-type iteration relying only on the energy, the use of the entropy-type function $F$ for the lower bound of the temperature
and the time-dependent coefficient based on spatial means in the functional in Section~\ref{sec:apriori}.
These models were used to work out details of several proofs along these lines,
to check computations, to search the literature, and to improve the presentation and language.
After using these tools, the authors reviewed and edited the content as needed and take full responsibility for the content of the published article.

\makeatletter
\providecommand*{\href}[2]{#2}
\@ifundefined{biblabellink@orig}{\let\biblabellink@orig\@biblabel}{}
\gdef\biblabellink@url{}
\providecommand*{\biblabellink}[1]{\gdef\biblabellink@url{#1}}
\def\@biblabel#1{\ifx\biblabellink@url\@empty\biblabellink@orig{#1}\else\href{\biblabellink@url}{\biblabellink@orig{#1}}\fi}
\makeatother

\end{document}